\documentclass[12pt]{amsart}
\usepackage{amsmath,amssymb,amsthm}
\usepackage{esint}
\usepackage{graphicx}
\usepackage{pgfplots}
\pgfplotsset{compat=1.18}
\usepackage{microtype}
\numberwithin{equation}{section}
\definecolor{rellichblue}{HTML}{154A73}
\definecolor{rellichturquoise}{HTML}{007F78}
\definecolor{rellichred}{HTML}{A13D32}
\usepackage[margin=2.8cm]{geometry}
\usepackage[colorlinks=true,linkcolor=blue,citecolor=blue,urlcolor=blue]{hyperref}

\newtheorem{theorem}{Theorem}[section]
\newtheorem{proposition}[theorem]{Proposition}
\newtheorem{lemma}[theorem]{Lemma}
\newtheorem{corollary}[theorem]{Corollary}
\theoremstyle{remark}
\newtheorem{remark}[theorem]{Remark}

\newcommand{\R}{\mathbb R}
\newcommand{\Sph}{\mathbb S^{n-1}}
\DeclareMathOperator{\dv}{div}

\title[The Lane--Emden conjecture via Rellich and De Giorgi--Stampacchia]{The Lane--Emden conjecture via the Rellich identity\\ and De Giorgi--Stampacchia truncations}
\author{Enzo Mitidieri}
\thanks{Dipartimento di Matematica, Informatica e Geoscienze,
Universit\`a degli Studi di Trieste, Via A.~Valerio 12/1, I-34127 Trieste, Italy.
Email: \texttt{mitidier@icloud.com}.}


\begin{document}

\begin{abstract}
We give a new proof of the Lane--Emden conjecture based on the Rellich
identity and on De Giorgi--Stampacchia truncations along rays. For
cooperative elliptic systems whose components are the Newtonian
potentials of their sources, we bound the cutoff flux in the localized
Rellich identity by the radial interaction of the two sources, with the
exact coefficient $n-2$. The comparison is made on superlevel components
along rays, in the Emden--Fowler variable, and the truncation losses are
controlled by averaging over the centre of the rays. The estimate holds
for continuous monotone reactions. It yields a Liouville theorem under
lower power bounds and a strict gap in the ratios of the primitives to
the reactions, which covers the subcritical Lane--Emden system and
nonhomogeneous systems with sums of powers.
\end{abstract}

\maketitle
\tableofcontents
\clearpage

\section{Introduction}\label{sec:intro}

Let $n\ge3$ and $p,q>0$. We consider positive classical solutions of
\begin{equation}\label{eq:LE}
 -\Delta u=v^p,\qquad -\Delta v=u^q\qquad\text{in }\R^n ,
\end{equation}
that is, pairs $u,v\in C^2(\R^n)$ with $u>0$ and $v>0$ at every point of $\R^n$ which satisfy \eqref{eq:LE} pointwise. For $pq>1$ the system is invariant under the dilations
\begin{equation}\label{eq:dil}
 u_R(x)=R^{\alpha}u(Rx),\qquad v_R(x)=R^{\beta}v(Rx),\qquad
 \alpha=\frac{2(p+1)}{pq-1},\quad\beta=\frac{2(q+1)}{pq-1},
\end{equation}
in the sense that $(u_R,v_R)$ is again a positive solution for every $R>0$; $\alpha$ and $\beta$ are the scaling exponents of $u$ and $v$ dictated by this invariance. More generally, for $z\in\R^n$ and $R>0$ we call
\begin{equation}\label{eq:dilz}
 u_{z,R}(x)=R^{\alpha}u(z+Rx),\qquad v_{z,R}(x)=R^{\beta}v(z+Rx)
\end{equation}
the rescaled solution centred at $z$; it is again a positive solution of \eqref{eq:LE}. The exponents satisfy $p\beta=\alpha+2$ and $q\alpha=\beta+2$. The critical hyperbola is
\[
 \frac1{p+1}+\frac1{q+1}=\frac{n-2}n,
\]
and a pair $(p,q)$ with $pq>1$ lies below it, and is called subcritical, if $\frac1{p+1}+\frac1{q+1}>\frac{n-2}n$.

\noindent Our main result is the following.

\begin{theorem}\label{thm:main}
Let $n\ge3$ and $p,q>0$ with
\begin{equation}\label{eq:sub}
 \frac1{p+1}+\frac1{q+1}>\frac{n-2}n .
\end{equation}
Then \eqref{eq:LE} has no solution $u,v\in C^2(\R^n)$ with $u>0$ and $v>0$.
\end{theorem}

No boundedness, decay, integrability or stability assumption is made on the solutions.

\begin{remark}\label{rem:lowdim}
The restriction $n\ge3$ is natural. For $n=1$ and $n=2$, and for every $p,q>0$, the only nonnegative solution of \eqref{eq:LE} is $u\equiv v\equiv0$; in particular there are no positive solutions. Indeed, if $u,v\ge0$ solve \eqref{eq:LE}, then $-\Delta u\ge0$ and $-\Delta v\ge0$. For $n=1$ this means that $u$ and $v$ are concave and nonnegative on the real line, and a concave function on $\R$ which is bounded from below is constant. For $n=2$ it is well known that a nonnegative superharmonic function in $\R^2$ is constant. In both cases $u$ and $v$ are constant, so that $v^p=-\Delta u=0$ and $u^q=-\Delta v=0$, that is, $u\equiv v\equiv0$.
\end{remark}

\begin{figure}[tbp]
\centering
\includegraphics[width=0.68\textwidth]{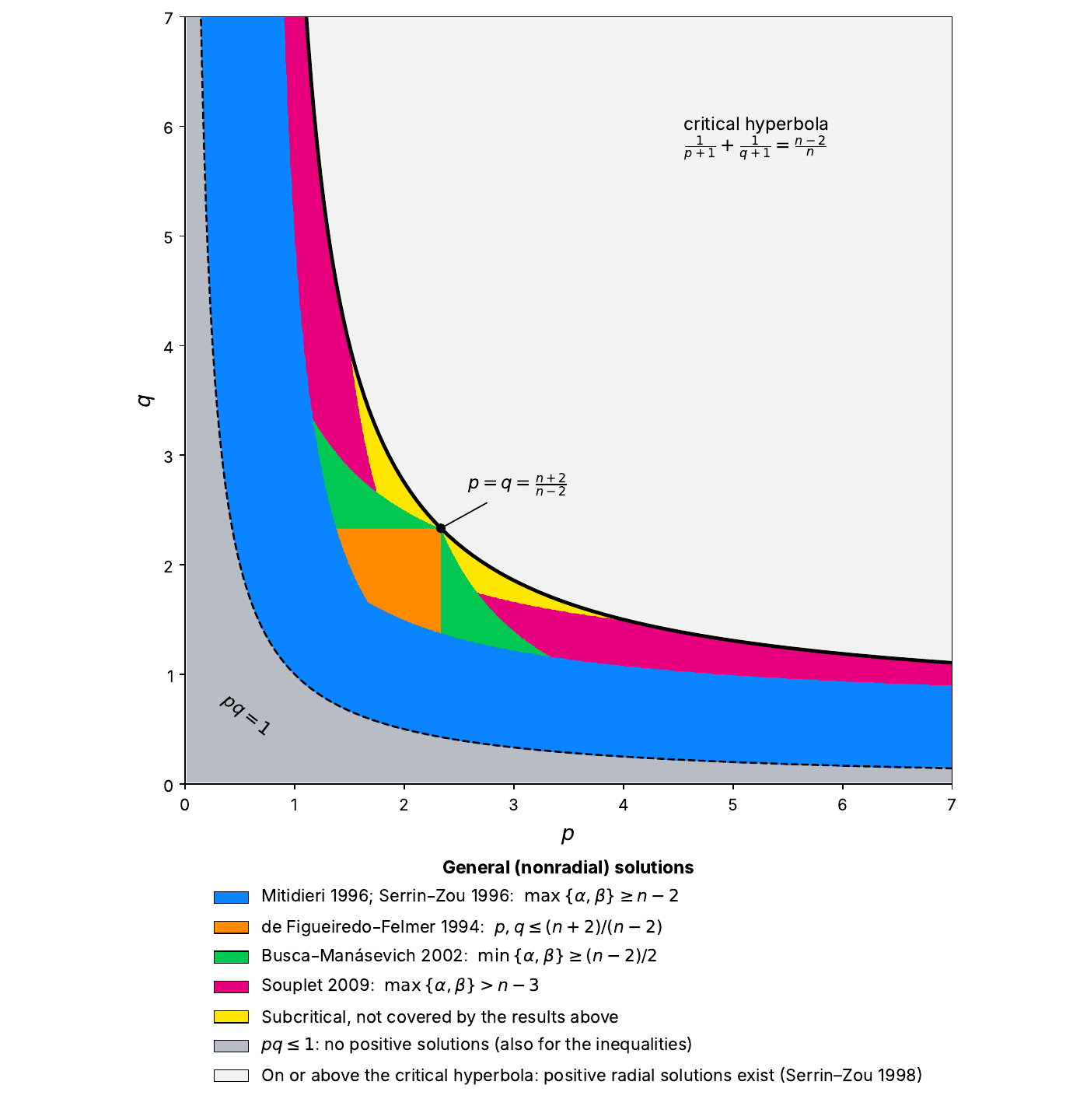}
\caption{The Lane--Emden conjecture for $n=5$: regions of the $(p,q)$-plane in which nonexistence of positive solutions of \eqref{eq:LE} has been proved for general (nonradial) solutions, with $\alpha,\beta$ as in \eqref{eq:dil}. Overlapping regions are coloured by the first listed result; the more recent partial regions of \cite{LLW,LuZ,LZ} are not shown. For $n=3$ and $n=4$ the full subcritical range is covered \cite{PQS,S}. For radial solutions the conjecture holds in the whole subcritical range \cite{M90,M93,M96,SZ}.}
\label{fig:regions}
\end{figure}

The conjecture that \eqref{eq:LE} has no positive solution in the subcritical range has a long history. In the Udine report \cite{M90} and in \cite{M93} the author proved a Rellich identity for Hamiltonian systems and deduced that the Dirichlet problem for \eqref{eq:LE} in a bounded star-shaped domain has no positive solution when $(p,q)$ lies on or above the critical hyperbola; the first complete result on the conjecture, for radial solutions, appeared there as well (see also \cite{M96}), and it was later obtained also by Serrin and Zou \cite{SZ}. On and above the hyperbola positive radial solutions exist \cite{SZ98}. The first nonradial results, in a restricted region of exponents, are in \cite{M96}: the differential inequalities $-\Delta u\ge v^p$, $-\Delta v\ge u^q$ have no positive solution when $\max\{\alpha,\beta\}\ge n-2$ (see also \cite{SZ}), a result later recovered by the nonlinear capacity method of Pohozaev and the author \cite{MP98,MP99,MP,MP99Dokl}. For nonradial solutions below the hyperbola the conjecture is further known for $p,q\le(n+2)/(n-2)$ by de Figueiredo and Felmer \cite{FF}, in dimension three by Serrin and Zou \cite{SZ} for solutions of polynomial growth and by Pol\'a\v{c}ik, Quittner and Souplet \cite{PQS} in general, in dimension four by Souplet \cite{S}, and in further partial regions in higher dimensions \cite{BM,LLW,LuZ,LZ,S}. Figure~\ref{fig:regions} shows, for $n=5$, the regions of the $(p,q)$-plane covered by these results.

Serrin and Zou's papers on existence and nonexistence are discussed in
the author's commentary on Lane--Emden systems in the first volume of the
\emph{Selected Papers of James Serrin} \cite{M14}.

A proof of the subcritical H\'enon--Lane--Emden conjecture, which
contains the classical Lane--Emden conjecture, was recently given in the
OpenAI preprint \cite{OAI} of 24 September 2026, together with a Lean
formalisation whose stated scope covers positive classical entire
solutions of the unweighted system in the whole subcritical range
\cite{OAILean}. Theorem~\ref{thm:main} is therefore not new as a
statement, and the one-dimensional pairing argument behind
Lemma~\ref{lem:interval} comes from \cite{OAI}. What the present paper
offers is a different route, built on the Rellich identity. Once the
identity is localized in $\R^n$, and nothing is known about the decay of
the solutions, cutoff terms remain to be controlled. Weighted identities
of Gidas--Spruck type \cite{GS} do this for the scalar equation, because
they are exact on the bubbles; for the system with $p\neq q$ the ground
state on the critical hyperbola is not explicit, and we do not know of a
local positive form of this type that reaches the hyperbola. Here the
cutoff flux is controlled by a nonlocal comparison along rays which keeps
the coefficient $n-2$ exactly. The same comparison gives a pressure
estimate for continuous nondecreasing reactions, with consequences for
nonhomogeneous systems (Section~\ref{sec:monotone}).

The argument follows a principle that has proved useful in other
nonlinear elliptic problems: a question about general solutions can often
be reduced to a related problem in which some symmetry is available. The
starting point is the radial result of \cite{M90,M93}. For radial
solutions the Emden--Fowler variable makes the cylindrical structure
explicit; for arbitrary solutions the same structure survives in the
interaction kernel on pairs of rays. The reduction is therefore made at
the level of the interaction integral, while the values of the solution
along the rays keep their full angular dependence. A reduction of this
kind to the radial setting was used for polyharmonic problems in
\cite{MPpos}.

Let us describe the proof. Since $u$ and $v$ are positive and
superharmonic, they are the convolutions of their sources with the Riesz
kernel \cite{CDMrepresentation}. The resulting inequalities in balls give
the capacity estimates, which bound the two source masses uniformly under
translations and dilations, and the representation expresses the
nonlinear energies through a common positive interaction measure.

We then localize the general vector-field Rellich identity of \cite{M93}
with the field $X(x)=\eta(x-x_0)(x-x_0)$, $\eta$ radial. Its derivative
splits into $\eta I_n$ and $-w\,\omega\otimes\omega$, where
$w=-(x-x_0)\cdot\nabla\eta(x-x_0)$ and $\omega$ is the direction from
$x_0$. The first part gives the interior coefficient, which detects the
critical hyperbola; the second isolates the radial interaction against
which the cutoff flux has to be measured.

The heart of the matter is this comparison. On two rays from $x_0$
meeting at an angle $\theta>0$ put $s=\log|x-x_0|$ and $s'=\log|y-x_0|$.
Once the radial factors are removed, the Newtonian kernel is proportional
to $\bigl(2\cosh(s-s')-2\cos\theta\bigr)^{(2-n)/2}$, which for fixed
$\theta$ is even and decreasing in $|s-s'|$. The De Giorgi--Stampacchia
truncations \cite{DG,St} split the superlevel sets on each ray into
intervals whose finite endpoints carry exactly the level values. The
interval comparison exploits the symmetry of the normalised kernel;
integration over the levels then produces the coefficients $1/(q+1)$ and
$1/(p+1)$ of the Rellich identity, and averaging over centres in a small
ball controls the long components responsible for the truncation error.

The outcome is a bound for the averaged cutoff flux with exactly the
factor $n-2$ needed to cancel the radial interaction in the Rellich
identity. In the strictly subcritical range a positive coefficient
remains. After the localization and truncation errors are absorbed, this
gives a local energy bound which is uniform over all rescaled solutions,
and the contradiction follows by dilation.

The pressure estimate is stated for continuous monotone reactions
(Theorem~\ref{thm:monotone-pressure}). Combined with the potential form
of the Rellich identity, it gives a Liouville theorem under lower power
bounds and a strict gap in the ratios of primitives to reactions
(Theorem~\ref{thm:monotone-liouville}); sums of powers
(Corollary~\ref{cor:mixed-powers}) are a typical nonhomogeneous example.

\subsection*{Notation}
For $r,s\in\R^n$, the tensor product $r\otimes s$ is the matrix with entries $(r\otimes s)_{ij}=r_i s_j$. In particular, $(r\otimes s)z=r(s\cdot z)$ and $\operatorname{tr}(r\otimes s)=r\cdot s$. We write $I_n$ for the identity matrix. Our convention for the Jacobian of a vector field is $(\nabla X)_{ij}=\partial_jX_i$, so $\dv X=\operatorname{tr}(\nabla X)$. The superscript $\mathrm T$ denotes transpose. For a function $F$ on $\Sph$, $\fint_{\Sph}F(e)\,de=|\Sph|^{-1}\int_{\Sph}F(e)\,de$, where $de$ is surface measure. The notation $F\asymp G$ for nonnegative quantities means that $cG\le F\le CG$ for positive constants $c,C$ with the stated dependencies.
$B_R(z)=\{x\in\R^n:|x-z|<R\}$ is the open ball and $B_R=B_R(0)$; $\Sph$ is the unit sphere of $\R^n$ and $|\Sph|$ its $(n-1)$-dimensional area. For a Lebesgue measurable set $A\subset\R^n$, $|A|$ is its Lebesgue measure, and for an interval $I\subset\R$, $|I|$ is its length. For a real number $t$ we write $t_+=\max\{t,0\}$. An integral without indicated domain is taken over $\R^n$, or over $\R^n\times\R^n$ when the integrand depends on two points. The function
\[
 K(z)=c_n|z|^{2-n}\quad(z\ne0),\qquad c_n=\frac1{(n-2)|\Sph|},
\]
is the fundamental solution of $-\Delta$, and for a nonnegative measurable $\varphi$ we write $(K*\varphi)(x)=\int K(x-y)\varphi(y)\,dy\in[0,\infty]$. Given a solution we put
\[
 f=u^q,\qquad g=v^p,\qquad a=\frac1{q+1},\qquad b=\frac1{p+1},
\]
so that $-\Delta u=g$ and $-\Delta v=f$; we call $f$ and $g$ the sources. A constant is called universal if it depends only on $n,p,q$ and on auxiliary parameters that are explicitly indicated, but not on the solution. Universal constants are denoted by $c$ and $C$ and may change from line to line; a subscript, as in $C_\kappa$ or $C_{\kappa,\delta}$, indicates the auxiliary parameters on which the constant depends.

\section{Capacity estimates and the representation of the solution}\label{sec:capacity}

\subsection{Green exhaustion and the exact Newtonian representation}
We first give the representation argument used for each component. This
also records why no decay assumption at infinity is being used.
\begin{lemma}[Green exhaustion]\label{lem:green-exhaustion}
Let $w\in C^2(\R^n)$, $n\ge3$, satisfy $w\ge0$ and
$-\Delta w=h\ge0$ pointwise, where $h$ is continuous. For
$K(z)=c_n|z|^{2-n}$, $c_n=((n-2)|\Sph|)^{-1}$, one has
\[
 w(x)=c+\int_{\R^n}K(x-y)h(y)\,dy\quad(x\in\R^n),
 \qquad c=\inf_{\R^n}w\ge0.
\]
In particular, the integral is finite at every $x$.
\end{lemma}
\begin{proof}
For $R>|x|$, let $G_R(x,y)$ denote the positive Dirichlet Green
function of $-\Delta$ in $B_R$, and let $H_R$ be the harmonic
function in $B_R$ whose boundary values agree with $w$. Green's
formula gives
\[
 w(x)=H_R(x)+\int_{B_R}G_R(x,y)h(y)\,dy.
\]
The maximum principle gives $H_R\ge0$. If $R_1<R_2$, then
$G_{R_1}(x,y)\le G_{R_2}(x,y)$ on $B_{R_1}$: in their difference
$G_{R_2}(x,\cdot)-G_{R_1}(x,\cdot)$ the singularities at $y=x$ cancel,
so it extends to a harmonic function in $B_{R_1}$, and its boundary
values $G_{R_2}(x,\cdot)|_{\partial B_{R_1}}$ are nonnegative; the
maximum principle gives the claim. The increasing limit is $K(x-y)$. For example, for $y\ne0$
the image formula is
\[
 G_R(x,y)=K(x-y)-\left(\frac R{|y|}\right)^{n-2}
 K\left(x-\frac{R^2y}{|y|^2}\right),
\]
and the second term tends to zero for fixed $x,y$ as $R\to\infty$;
the case $y=0$ follows from $G_R(x,0)=K(x)-c_nR^{2-n}$.
Monotone convergence and $H_R\ge0$ imply
\[
 P(x):=\int_{\R^n}K(x-y)h(y)\,dy\le w(x)<\infty.
\]

We justify the regularity and the equation for $P$. On a compact set
of $x$ values, split $h$ into its restriction to a larger ball and
its complement. The local part is continuous after convolution with
$K$: the integral on a ball of radius $\varepsilon$ around the
singularity is at most $C\|h\|_\infty\varepsilon^2$, uniformly in
$x$, while away from that ball dominated convergence applies. For
the tail, $K(x-y)\le C K(-y)$ uniformly for $x$ in the fixed compact
set, and $K(-y)h(y)$ is integrable because $P(0)<\infty$. Thus
dominated convergence proves continuity of the tail and of $P$.

If $\phi\in C_c^\infty(\R^n)$, Tonelli's theorem and $P\le w$ give
\[
 \int_{\R^n}h(y)\int_{\R^n}K(x-y)|\Delta\phi(x)|\,dx\,dy
 =\int_{\R^n}P(x)|\Delta\phi(x)|\,dx<\infty.
\]
Fubini is therefore legitimate, and the normalization
$-\Delta K=\delta_0$ yields
$\int P(-\Delta\phi)=\int h\phi$. Hence $w-P$ is a distributionally
harmonic continuous function. It is classical harmonic and
nonnegative. Put $\psi=w-P\ge0$. Each $\partial_i\psi$ is harmonic, so by the mean value
property and the divergence theorem,
$\partial_i\psi(x)=|B_R|^{-1}\int_{B_R(x)}\partial_i\psi=|B_R|^{-1}\int_{\partial B_R(x)}\psi\,\nu_i\,d\mathcal H^{n-1}$;
since $\psi\ge0$, $|\nu_i|\le1$ and $|\partial B_R|/|B_R|=n/R$, the mean
value property on the sphere gives $|\partial_i\psi(x)|\le n\,\psi(x)/R$; letting $R\to\infty$ shows that
$w-P$ is a constant $c\ge0$.

Finally, $\inf_{\R^n}P=0$. Set
$A_R(y)=|B_R|^{-1}\int_{B_R}K(x-y)\,dx$. If $|y|\le2R$, local
integrability of $K$ gives $A_R(y)\le C_nR^{2-n}\le C_n'K(-y)$;
if $|y|>2R$, then $|x-y|\ge|y|/2$ on $B_R$, and
$A_R(y)\le C_nK(-y)$. For each fixed $y\ne0$,
$A_R(y)\to0$. Since $K(-y)h(y)$ is integrable, dominated convergence
and Tonelli show
$|B_R|^{-1}\int_{B_R}P(x)\,dx=\int A_R(y)h(y)\,dy\to0$.
Because $P\ge0$, this implies $\inf P=0$, and therefore
$c=\inf w$. This proves the lemma.
\end{proof}

For the Lane--Emden pair, $h=v^p$ when $w=u$ and $h=u^q$ when
$w=v$. The lemma gives finite potentials and constants $l_u,l_v\ge0$:
\begin{equation}\label{eq:rep}
 u(x)=l_u+\int_{\R^n}K(x-y)v(y)^p\,dy,\qquad
 v(x)=l_v+\int_{\R^n}K(x-y)u(y)^q\,dy.
\end{equation}
This is the classical second-order Riesz representation; related
representation formulae are given in
\cite{CDMrepresentation,DMPrepresentation,MPpos}.

The inequalities in a ball follow at once. By \eqref{eq:rep},
$u\ge K*g$ and $v\ge K*f$, and since $|x-y|<2R$ for $x,y\in B_R(z)$ we have
$K(x-y)\ge c_n(2R)^{2-n}$ there. Consequently, for every $z\in\R^n$ and $R>0$,
\begin{equation}\label{eq:lower}
 u(x)\ge cR^{2-n}\int_{B_R(z)}g,\qquad
 v(x)\ge cR^{2-n}\int_{B_R(z)}f
 \quad(x\in B_R(z)),
\end{equation}
with $c=2^{2-n}c_n$.

A simple argument by contradiction shows that $l_u=l_v=0$. If
$l_u>0$, then $u\ge l_u$ everywhere, so $u^q\ge l_u^q$ and
\eqref{eq:rep} gives
\[
 v(x)\ge\int_{\R^n}K(x-y)\,u(y)^q\,dy\ge l_u^q\,c_n\int_{\R^n}|x-y|^{2-n}\,dy=+\infty ,
\]
which is impossible, since $v(x)$ is finite. The divergence is explicit:
in polar coordinates about $x$, its tail is a positive multiple of
$\int_1^\infty r^{2-n}r^{n-1}\,dr=\int_1^\infty r\,dr=\infty$.
Thus $l_u=0$. If $l_v>0$, the same argument with $u,v$ interchanged
forces $u(x)=+\infty$, so $l_v=0$ as well. Therefore $u$ and $v$ are
exactly the Riesz potentials of the
sources:
\begin{equation}\label{eq:rep0}
 u=K*g,\qquad v=K*f\qquad\text{in }\R^n .
\end{equation}

\begin{lemma}\label{lem:pq}
If \eqref{eq:LE} has a positive solution, then $pq>1$.
\end{lemma}

\begin{proof}
Continuity and positivity on $\overline B_R$ give positive minima
$a_R=\min_{\overline B_R}u$ and $b_R=\min_{\overline B_R}v$.
Apply \eqref{eq:lower} with $z=0$. Since
$\int_{B_R}g\ge |B_R|b_R^p$ and
$\int_{B_R}f\ge |B_R|a_R^q$, we obtain
\[
 a_R\ge c_1R^2b_R^p,\qquad
 b_R\ge c_1R^2a_R^q,
 \qquad c_1=c|B_1|>0.
\]
Raising the second inequality to the power $p$ and inserting it
into the first gives
$a_R\ge c_1^{p+1}R^{2+2p}a_R^{pq}$, or
\[
 a_R^{1-pq}\ge c_1^{p+1}R^{2+2p}.
\]
If $pq\le1$, then $1-pq\ge0$ and
$a_R^{1-pq}\le u(0)^{1-pq}$; for $pq=1$ the left side is $1$.
The right side tends to infinity as $R\to\infty$, a contradiction.
Thus $pq>1$.
\end{proof}

From now on $pq>1$, and $\alpha,\beta$ are defined by \eqref{eq:dil}. The following estimates are the capacity estimates of \cite{MP}; the short proof below uses only the inequalities in a ball \eqref{eq:lower}, which are a consequence of the representation \eqref{eq:rep}.

\begin{proposition}\label{prop:mass}
There is a universal $C$ such that every solution satisfies, for all $z\in\R^n$ and $R>0$,
\begin{equation}\label{eq:mass}
 \int_{B_R(z)}f\le CR^{n-2-\beta},\qquad\int_{B_R(z)}g\le CR^{n-2-\alpha}.
\end{equation}
Moreover $u=K*g$ and $v=K*f$, and the rescaled solutions \eqref{eq:dilz} satisfy, for every $z\in\R^n$ and $R>0$, with $f,g$ the sources of $(u_{z,R},v_{z,R})$,
\begin{equation}\label{eq:local}
 \begin{aligned}
 \int_{B_4}(f+g+u+v)&\le C,\\
 \int_{\{|x-y|\ge\ell\}}K(x-y)\bigl(f(y)+g(y)\bigr)\,dy
   &\le C\ell^{2-n}\quad(x\in B_2,\ 0<\ell\le1).
 \end{aligned}
\end{equation}
\end{proposition}

\begin{proof}
Fix a centre $z\in\R^n$ and define the two positive unit-ball
masses
\[
 M_f(z)=\int_{B_1(z)}f(x)\,dx,\qquad
 M_g(z)=\int_{B_1(z)}g(x)\,dx.
\]
By \eqref{eq:lower}, for every $x\in B_1(z)$,
$v(x)\ge cM_f(z)$ and $u(x)\ge cM_g(z)$. Raising the first
inequality to power $p$, integrating, and using $g=v^p$ gives
$M_g(z)\ge c_1M_f(z)^p$, where $c_1=|B_1|c^p>0$.
Likewise $M_f(z)\ge c_2M_g(z)^q$, with
$c_2=|B_1|c^q>0$. Consequently
\[
 M_f(z)\ge c_2c_1^qM_f(z)^{pq},\qquad
 M_g(z)\ge c_1c_2^pM_g(z)^{pq}.
\]
The masses are positive. Dividing by the first power of each mass
and using $pq>1$ yields
\[
 M_f(z)\le(c_2c_1^q)^{-1/(pq-1)},\qquad
 M_g(z)\le(c_1c_2^p)^{-1/(pq-1)}.
\]
These constants are independent of the centre.

For a translate and dilation \eqref{eq:dilz}, the rescaled
components satisfy the same Lane--Emden system. Indeed, the
chain rule contributes $R^{\alpha+2}$ to $-\Delta u_{z,R}$,
whereas $v_{z,R}^p$ contributes $R^{p\beta}$; these exponents
agree because $p\beta=\alpha+2$. The second equation follows
from $q\alpha=\beta+2$. The preceding unit-ball mass estimates
therefore hold for every rescaled pair with the same constants.
A change of variables gives
\[
 \int_{B_1}u_{z,R}^q\,dx
 =R^{q\alpha-n}\int_{B_R(z)}f(y)\,dy
 =R^{\beta+2-n}\int_{B_R(z)}f(y)\,dy,
\]
\[
 \int_{B_1}v_{z,R}^p\,dx
 =R^{p\beta-n}\int_{B_R(z)}g(y)\,dy
 =R^{\alpha+2-n}\int_{B_R(z)}g(y)\,dy.
\]
Solving these inequalities for the original masses proves
\eqref{eq:mass}.

We next prove the local integral and truncated-potential bounds
for an arbitrary rescaled solution. Let $h$ be either one of its
sources. Put $\lambda=\beta$ if $h=f$ and $\lambda=\alpha$ if
$h=g$. Applying \eqref{eq:mass} to this rescaled solution gives
\[
 \int_{B_L(\xi)}h(y)\,dy\le CL^{n-2-\lambda}
 \quad(\xi\in\R^n,\ L>0).
\]
If $x\in B_4$ and $|y|\ge8$, then
$|x-y|\ge |y|-|x|\ge |y|/2$. Decompose $\{|y|\ge8\}$ into
$A_j=\{2^j\le|y|<2^{j+1}\}$, $j\ge3$. On $A_j$,
$K(x-y)\le C2^{-j(n-2)}$, so
\[
 \int_{A_j}K(x-y)h(y)\,dy
 \le C2^{-j(n-2)}\int_{B_{2^{j+1}}}h
 \le C2^{-j\lambda}.
\]
Since $\lambda>0$, summing the geometric series proves a uniform
bound for the potential contributed by the exterior of $B_8$.

For its interior contribution, Tonelli's theorem applies because
the integrand is nonnegative. Moreover $x\in B_4$, $y\in B_8$
implies $x-y\in B_{12}$, and therefore
\[
 \int_{B_4}\int_{B_8}K(x-y)h(y)\,dy\,dx
 \le \left(\int_{B_{12}}K(z)\,dz\right)\int_{B_8}h(y)\,dy
 \le C.
\]
The kernel integral is finite: in polar coordinates it equals
$c_n|\Sph|\int_0^{12}r^{2-n}r^{n-1}\,dr
=c_n|\Sph|\int_0^{12}r\,dr$. The source mass on $B_8$ is uniformly
bounded by \eqref{eq:mass}. Combining this with the exterior
potential estimate and $u=K*g$, $v=K*f$ proves
$\int_{B_4}(u+v)\le C$. The source part
$\int_{B_4}(f+g)\le C$ follows directly from \eqref{eq:mass}.

Finally, fix $x\in B_2$ and $0<\ell\le1$. On
$B_8\cap\{|x-y|\ge\ell\}$, the radial function
$r\mapsto r^{2-n}$ is decreasing, so
$K(x-y)\le c_n\ell^{2-n}$. Its integral against $h$ is at most
$C\ell^{2-n}\int_{B_8}h\le C\ell^{2-n}$. The contribution of
$|y|>8$ is bounded by the preceding geometric series. Since
$\ell^{2-n}\ge1$ for $0<\ell\le1$, that uniform exterior bound
is also bounded by $C\ell^{2-n}$. Adding the estimates for both
sources proves the second assertion in \eqref{eq:local}.
\end{proof}

\begin{remark}[Convergence and normalization of the representation]\label{rem:representation}
The convergence of the potentials in \eqref{eq:rep0} can also be read directly
from \eqref{eq:mass}. On $B_1(x)$ the integrals are finite because $K$
is locally integrable and $f,g$ are continuous. On the dyadic annuli
$A_j(x)=\{2^j\le|x-y|<2^{j+1}\}$, $j\ge0$,
\[
 \begin{aligned}
 \int_{A_j(x)}K(x-y)g(y)\,dy
 &\le C2^{-j(n-2)}\int_{B_{2^{j+1}}(x)}g
 \le C2^{-j\alpha},\\
 \int_{A_j(x)}K(x-y)f(y)\,dy
 &\le C2^{-j\beta}.
 \end{aligned}
\]
and the series converge since $\alpha,\beta>0$. With
$K(x)=\frac{1}{(n-2)|\Sph|}|x|^{2-n}$, $-\Delta K=\delta_0$, the
coefficients in $u=K*g$, $v=K*f$ are exactly one. More generally, if a pair
of integral equations is written with positive multiplicative coefficients,
\[
 u=A\,I_2(v^p),\qquad v=B\,I_2(u^q),\qquad A,B>0,
\]
where $I_2$ is a fixed Riesz potential of order two, then $U=\lambda u$,
$V=\mu v$ satisfy $U=I_2(V^p)$, $V=I_2(U^q)$ provided $\mu^p=A\lambda$ and
$\lambda^q=B\mu$, that is, since $pq>1$,
\[
 \mu=(A^qB)^{1/(pq-1)},\qquad\lambda=(AB^p)^{1/(pq-1)} .
\]
The additive constants $l_u,l_v$ in \eqref{eq:rep} cannot be removed by
such a rescaling; they vanish by the argument by contradiction given above.
\end{remark}

For every solution the integrals $\int_{B_R}u^{q+1}$ and $\int_{B_R}v^{p+1}$ are finite for every $R>0$, by continuity. Since $\alpha(q+1)=\beta(p+1)=\alpha+\beta+2$, the dilations \eqref{eq:dil} give
\begin{equation}\label{eq:energyscaling}
 \int_{B_1}\bigl(u_R^{q+1}+v_R^{p+1}\bigr)=R^{\alpha+\beta+2-n}\int_{B_R}\bigl(u^{q+1}+v^{p+1}\bigr),
\end{equation}
and, since $\alpha+\beta+2=\frac{2(p+1)(q+1)}{pq-1}$ and $(p+1)(q+1)-(pq-1)=p+q+2$, condition \eqref{eq:sub} is equivalent to $\alpha+\beta+2-n>0$. Moreover the number
\begin{equation}\label{eq:gamma}
 \gamma:=n(a+b)-(n-2)
\end{equation}
is positive exactly when \eqref{eq:sub} holds. The proof of Theorem~\ref{thm:main} consists in a bound for the left side of \eqref{eq:energyscaling} which is uniform over all solutions.

\section{The Rellich identity with a cutoff}\label{sec:rellich}

We use the following cutoff. Let $d(x)=\min\{1,(2-|x|)_+\}$, a $1$-Lipschitz function which equals $1$ on $\overline B_1$, is positive in $B_2$ and vanishes outside $B_2$; fix the integers
\[
 m=n+3,\qquad k=n(m+1)+1,\qquad N=k+n+2,
\]
and put
\[
 \begin{aligned}
 \eta(x)&=\bigl[(1-(|x|-1)_+^3)_+\bigr]^N,\qquad
 w(x)=-x\cdot\nabla\eta(x),\\
 X(x)&=x\,\eta(x),\qquad
 \omega_x=\frac{x}{|x|}\quad(x\ne0).
 \end{aligned}
\]
Thus $\eta$ is the cutoff, $X$ the dilation field cut off by $\eta$, $w$ the radial derivative of the cutoff with the sign that makes it nonnegative, and $\omega_x$ the radial direction. Then $\eta=1$ on $B_1$, $\eta\in C^2(\R^n)$ is supported in $\overline B_2$, $w\ge0$ is supported in $1\le|x|\le2$, and
\begin{equation}\label{eq:cutoff}
\begin{gathered}
 d^N\le\eta\le Cd^N,\qquad|\nabla\eta|+w\le Cd^{N-1},\\
 |\nabla^2\eta|+|\nabla w|+|\nabla^2X|\le Cd^{N-2},\qquad d(x)\,w(x)\le C\eta(x),
\end{gathered}
\end{equation}
with $C$ depending only on $n$. Indeed, write $\eta(x)=\eta(r)$ with $r=|x|$, and for $1<r<2$ put $t=r-1\in(0,1)$, so that $d=1-t$ and
\[
 \eta=\phi^N,\qquad \phi(t)=1-t^3=d\,(1+t+t^2),\qquad d\le\phi\le3d .
\]
In particular $d^N\le\eta\le3^Nd^N$. The radial derivatives are
\[
 \eta'(r)=-3Nt^2\phi^{N-1},\qquad
 \eta''(r)=-6Nt\,\phi^{N-1}+9N(N-1)t^4\phi^{N-2},
\]
so that, since $0<t<1$ and $\phi\le3d\le3$,
\[
 |\eta'|\le N3^Nd^{N-1},\qquad |\eta''|\le 3N^2\,3^{N}d^{N-2}.
\]
Both vanish as $t\downarrow0$ and as $t\uparrow1$, so $\eta\in C^2(\R^n)$, with $\eta=1$ on $\overline B_1$ and $\eta=0$ outside $B_2$. In Cartesian coordinates $\partial_j\eta=\eta'\omega_j$ and
\[
 \partial_{jk}\eta=\eta''\,\omega_j\omega_k+\frac{\eta'}{r}\,(\delta_{jk}-\omega_j\omega_k),
\]
so $|\nabla\eta|\le|\eta'|$ and $|\nabla^2\eta|\le|\eta''|+|\eta'|$, because $r>1$. Next $w=-r\eta'=3Nrt^2\phi^{N-1}\ge0$, hence $w\le2N3^Nd^{N-1}$, and $w$ is radial with $w'(r)=-\eta'-r\eta''$, so $|\nabla w|\le|\eta'|+2|\eta''|$. Finally $\partial_{jk}X_i=\delta_{ij}\partial_k\eta+\delta_{ik}\partial_j\eta+x_i\partial_{jk}\eta$, so every entry of $\nabla^2X$ is at most $2|\nabla\eta|+2|\nabla^2\eta|$. Since $d\le1$, all these bounds are of the form $Cd^{N-2}$, and $dw\le2N3^Nd^N\le2N3^N\eta$. This proves \eqref{eq:cutoff}.

For $x\ne0$, $\partial_j\eta=\eta'(|x|)(\omega_x)_j$, where the prime denotes differentiation of the radial profile. Since $w=-|x|\eta'(|x|)$, the product rule gives
\[
 \partial_jX_i=\eta\delta_{ij}+x_i\partial_j\eta
 =\eta\delta_{ij}-w(\omega_x)_i(\omega_x)_j .
\]
Here $\delta_{ij}$ is one for $i=j$ and zero otherwise. Thus $\nabla X=\eta I_n-w\,\omega_x\otimes\omega_x$ and $\dv X=n\eta-w$, since $|\omega_x|=1$. At $x=0$ the derivative is $I_n$, as $X=x$ on $B_1$. We write
\[
 E_f=\int\eta\,u^{q+1},\quad E_g=\int\eta\,v^{p+1},\quad E=E_f+E_g,\qquad W_f=\int w\,u^{q+1},\quad W_g=\int w\,v^{p+1}.
\]
These are finite by local continuity of $u,v$ and the bounded compact support of $\eta,w$. The quantity $aW_f+bW_g$ is the cutoff flux: it is the contribution of the region $1<|x|<2$, where $\eta$ is not constant, to the left side of the Rellich identity below.

\subsection*{The potential form}
We derive the cutoff identity directly from $u=K*g$, $v=K*f$. The differential Rellich identity is recalled in Appendix~\ref{app:rellich}. Define the nonnegative interaction measure on $\R^n\times\R^n$,
\[
 d\mu(x,y)=f(x)g(y)K(x-y)\,dx\,dy,
\]
which gives no mass to the diagonal $\{x=y\}$. Integrating out one of the two variables, by Tonelli's theorem and Proposition~\ref{prop:mass},
\begin{equation}\label{eq:partial}
\begin{aligned}
 \int_{y\in\R^n}d\mu(x,y)&=f(x)\,(K*g)(x)\,dx=u^{q+1}(x)\,dx,\\
 \int_{x\in\R^n}d\mu(x,y)&=g(y)\,(K*f)(y)\,dy=v^{p+1}(y)\,dy,
\end{aligned}
\end{equation}
so that for every nonnegative measurable function $\varphi$ on $\R^n$
\[
 \int\varphi(x)\,d\mu(x,y)=\int\varphi\,u^{q+1},\qquad\int\varphi(y)\,d\mu(x,y)=\int\varphi\,v^{p+1}.
\] For $x\ne y$, and $x\ne0$ in the second formula, put
\[
 \Phi(x,y)=\frac{(X(x)-X(y))\cdot(x-y)}{|x-y|^2},\qquad D(x,y)=\frac{((x-y)\cdot\omega_x)^2}{|x-y|^2}\in[0,1].
\]
$D(x,y)$ is the squared cosine of the angle between $x-y$ and the radial direction at $x$.

\begin{lemma}\label{lem:virial}
Every solution satisfies
\begin{equation}\label{eq:virial}
 a(nE_f-W_f)+b(nE_g-W_g)=(n-2)\int\Phi\,d\mu ,
\end{equation}
with an absolutely convergent integral on the right.
\end{lemma}

\begin{proof}
The left side equals $-\int fX\cdot\nabla u-\int gX\cdot\nabla v$: indeed $-\int u^qX\cdot\nabla u=a\int u^{q+1}\dv X=a(nE_f-W_f)$, and similarly for $v$. Since $u=K*g$ with $g$ continuous and the potential converging locally uniformly by \eqref{eq:local}, we may differentiate under the integral sign:
\[
 \nabla u(x)=\int\nabla K(x-y)\,g(y)\,dy,\qquad\nabla K(z)=-(n-2)\,\frac{z}{|z|^2}\,K(z).
\]
Here is a justification of the differentiation and exchange
of integrals. The singularity of $\nabla K$ is bounded by
$C|z|^{1-n}$, which is integrable near the origin. For
$x$ in the cutoff support the integral over $|x-y|<1$
is thus bounded by a constant times the supremum of $g$
on a compact set. For $|x-y|\ge1$, the bound
$|\nabla K(x-y)|\le(n-2)K(x-y)$ and \eqref{eq:local}
give a uniform bound. The formula for the gradient may
first be taken in distributions, using Fubini against
compactly supported smooth tests. The local convolution
of the integrable singularity with the locally bounded
continuous source is continuous, and the far integral
converges locally uniformly by the tail bound and
comparison of $|x-y|$ with $|y|$ on compact $x$-sets.
Consequently the distributional formula agrees with
the classical gradient. The same reasoning applies to
$\nabla v$. Multiplication by $f|X|$ or $g|X|$ and
integration over the compact support preserve absolute
convergence. Finally the two terms before symmetrizing are
\[
 (n-2)\int\frac{X(x)\cdot(x-y)}{|x-y|^2}\,d\mu,
 \qquad
 -(n-2)\int\frac{X(y)\cdot(x-y)}{|x-y|^2}\,d\mu.
\]
The second sign comes from exchanging $x$ and $y$ in
the integral involving $\nabla v$. Adding gives \eqref{eq:virial}.
\end{proof}

For $x\ne y$, put $\theta=(x-y)/|x-y|$. The fundamental theorem of calculus gives
\[
 \Phi(x,y)=\int_0^1\theta^{\rm T}(\nabla X)^{\rm sym}\bigl(y+t(x-y)\bigr)\theta\,dt .
\]
Indeed, integrating $\nabla X(y+t(x-y))(x-y)$ gives $X(x)-X(y)$, and the skew-symmetric part contributes zero to the quadratic form. Thus the potential identity measures the derivative of the field in the direction joining the interacting points. For pairs at short distance, Taylor's formula gives $\Phi(x,y)\approx(x-y)\cdot\nabla X(x)(x-y)/|x-y|^2=\eta(x)-w(x)D(x,y)$. The term $\eta(x)$ integrates to $E_f$, and the cutoff flux is compared with the interaction
\[
 T=\int w(x)D(x,y)\,d\mu(x,y),
\]
which is finite because $0\le D\le1$ and $\int w(x)\,d\mu=W_f$.
We call $T$ the radial interaction.

\subsection*{Centres}
The origin plays no special role. For $x_0\in\R^n$ the pair $(u(\cdot+x_0),v(\cdot+x_0))$ is again a solution, so all the formulas above hold with the cutoff centred at $x_0$. We put
\[
 \eta_{x_0}(x)=\eta(x-x_0),\quad w_{x_0}(x)=w(x-x_0),\quad X_{x_0}(x)=X(x-x_0),\quad d_{x_0}(x)=d(x-x_0),
\]
and, for $x\ne x_0$ and $x\ne y$,
\[
 \begin{aligned}
 \omega^{x_0}_x&=\frac{x-x_0}{|x-x_0|},\\
 D^{x_0}(x,y)&=\frac{((x-y)\cdot\omega^{x_0}_x)^2}{|x-y|^2},\\
 \Phi^{x_0}(x,y)&=\frac{(X_{x_0}(x)-X_{x_0}(y))\cdot(x-y)}{|x-y|^2}.
 \end{aligned}
\]
The energies, the fluxes and the radial interaction with centre $x_0$ are
\begin{gather*}
 E^{x_0}_f=\int\eta_{x_0}u^{q+1},\qquad E^{x_0}_g=\int\eta_{x_0}v^{p+1},\qquad E^{x_0}=E^{x_0}_f+E^{x_0}_g,\\
 W^{x_0}_f=\int w_{x_0}u^{q+1},\qquad W^{x_0}_g=\int w_{x_0}v^{p+1},
\end{gather*}
and $T^{x_0}=\int w_{x_0}(x)D^{x_0}(x,y)\,d\mu(x,y)$; for $x_0=0$ they are the quantities defined above. Fix $\kappa=\frac18$, let $\vartheta=|B_\kappa|^{-1}\mathbf 1_{B_\kappa}$, and denote by a bar the average over the centres, for instance
\[
 \overline E=\int\vartheta(x_0)E^{x_0}\,dx_0=\int\bar\eta\,(u^{q+1}+v^{p+1}),\qquad \bar\eta=\vartheta*\eta .
\]
Then $0\le\bar\eta\le1$, $\bar\eta=1$ on $B_{1-\kappa}$ and $\bar\eta$ vanishes outside $B_{2+\kappa}$.

\begin{lemma}\label{lem:loc}
For every $\varepsilon>0$ there is a universal $C_\varepsilon$ such that, for every $x_0\in\R^n$,
\begin{equation}\label{eq:loc}
 |E^{x_0}_f-E^{x_0}_g|+\int\bigl|\Phi^{x_0}(x,y)-\eta_{x_0}(x)+w_{x_0}(x)D^{x_0}(x,y)\bigr|\,d\mu(x,y)\le\varepsilon E^{x_0}+C_\varepsilon .
\end{equation}
\end{lemma}

\begin{proof}
By translation invariance we may take $x_0=0$. Fix $0<\delta<1/4$ and, for $z\in B_2$, put $\ell(z)=\delta d(z)^m$. A pair $(x,y)$ with $x\ne y$ is called close if $|x-y|\le\ell(z)$ for some $z\in\{x,y\}\cap B_2$, and far otherwise. Pairs with $x,y\notin B_2$ do not contribute, since then $\Phi$, $\eta(x)$, $\eta(y)$ and $w(x)$ all vanish. Since $d$ is $1$-Lipschitz, along the segment $[x,y]$ of a close pair $d$ stays between $(1-\delta)d(z)$ and $(1+\delta)d(z)$, so the segment lies in $B_2$. Taylor's formula and \eqref{eq:cutoff} give on close pairs
\[
 |\Phi-\eta(x)+w(x)D|\le C\delta d(z)^{N-2+m},\qquad|\eta(x)-\eta(y)|\le C\delta d(z)^{N-1+m}.
\]
For example, with $h=x-y$, the fundamental theorem of calculus
gives
\[
 \Phi-\frac{h\cdot\nabla X(x)h}{|h|^2}
 =\int_0^1\frac{h\cdot
 [\nabla X(x-th)-\nabla X(x)]h}{|h|^2}\,dt.
\]
The integrand is at most $|\nabla X(x-th)-\nabla X(x)|\le t|h|\sup_{[x,y]}|\nabla^2X|\le Ct|h|d(z)^{N-2}$ in absolute value, by the mean value theorem, \eqref{eq:cutoff} and the comparability $d\le(1+\delta)d(z)$ on the segment.
Integrating and using $|h|\le\delta d(z)^m$ proves the first
estimate. Apply the same segment argument to $\eta$ and $w$
using their first derivatives. Since $m\ge2$ and $d\le1$,
the resulting powers are bounded by $d(z)^N$.
Comparability of the two endpoint distances to $d(z)$ and
$d^N\le\eta$ then give the bound by the sum of cutoff weights.

The weight difference $|w(x)-w(y)|$ satisfies the first bound by \eqref{eq:cutoff}. All three are at most $C\delta(\eta(x)+\eta(y))$. Their integral over close pairs is at most $C\delta E$ by \eqref{eq:partial}.

For a far pair, $|\Phi|\le(|X(x)|+|X(y)|)/|x-y|$ and $0\le D\le1$, so all three integrands are at most $C\sum_z\bigl(d(z)^{N-1}+d(z)^N/\ell(z)\bigr)$, the sum running over the points $z\in\{x,y\}\cap B_2$. The terms attached to $x$ are bounded, by \eqref{eq:local}, by
\[
 C\int_{B_2}f(x)\Bigl(d^{N-1}+\frac{d^N}{\ell}\Bigr)\ell^{2-n}\,dx\le C\int_{B_2}f\bigl(\delta^{2-n}d^{4n+8}+\delta^{1-n}d^{3n+6}\bigr)\le C_\delta .
\]
The corresponding terms attached to $y$ are bounded by the
same calculation with $g$ in place of $f$. Here the powers of $d$ are $N-1-m(n-2)=4n+8$ and
$N-m(n-1)=3n+6$, respectively, obtained by substituting
$N=nm+2n+3$ and $m=n+3$. Both are nonnegative. Thus the
last integration requires only the source mass bound.

Finally $E_f-E_g=\int(\eta(x)-\eta(y))\,d\mu$. Choosing $\delta$ small proves \eqref{eq:loc}.
The same calculation, before choosing $\delta$, yields
\begin{equation}\label{eq:capdiff}
 \int|w_{x_0}(x)-w_{x_0}(y)|\,d\mu\le C\delta E^{x_0}+C_\delta.
\end{equation}
\end{proof}

\begin{lemma}[Averaged Rellich balance]\label{lem:balance}
For every $\varepsilon>0$,
\begin{equation}\label{eq:exact}
 \frac{\gamma}{2}\overline E
 =a\overline W_f+b\overline W_g-(n-2)\overline T+\mathcal R,
 \qquad |\mathcal R|\le\varepsilon\overline E+C_\varepsilon .
\end{equation}
\end{lemma}

\begin{proof}
Set $Q^{x_0}=\int(\Phi^{x_0}-\eta_{x_0}(x)+w_{x_0}(x)D^{x_0})\,d\mu$.
The marginal identities \eqref{eq:partial} give
$\int\Phi^{x_0}\,d\mu=E_f^{x_0}-T^{x_0}+Q^{x_0}$.
Insert this in \eqref{eq:virial} at centre $x_0$. With
$c_1=na-(n-2)$ and $c_2=nb$, the resulting identity is
\[
 c_1 E_f^{x_0}+c_2 E_g^{x_0}
 =aW_f^{x_0}+bW_g^{x_0}-(n-2)T^{x_0}+(n-2)Q^{x_0}.
\]
On averaging, the left side equals
$\tfrac\gamma2\overline E+\tfrac{c_1-c_2}2(\overline E_f-\overline E_g)$
because $c_1+c_2=\gamma$. The last difference and the average of $Q^{x_0}$
are controlled by Lemma~\ref{lem:loc}, with the error parameter in that lemma chosen small
enough in terms of $n$, $c_1$ and $c_2$.
\end{proof}

\begin{theorem}[Pressure estimate for monotone reactions]\label{thm:monotone-pressure}
Let $n\ge3$, and let $H,F:[0,\infty)\to[0,\infty)$ be continuous,
nondecreasing functions with $F(0)=H(0)=0$. Suppose $u,v$ are nonnegative,
continuous functions on $\R^n$ with exact representations
\[
 u=K*g,\qquad v=K*f,\qquad f=H(u),\quad g=F(v),
\]
and that the mass and truncated potentials on the left sides of
\eqref{eq:local} satisfy the bounds there with a common constant $C_*$.
Define
\[
 \mathcal H(t)=\int_0^t H(s)\,ds,\qquad
 \mathcal F(t)=\int_0^t F(s)\,ds.
\]
With the same cutoff and average over centres as above, let
$E_f^{x_0}=\int\eta_{x_0}uf$, $E_g^{x_0}=\int\eta_{x_0}vg$,
$E^{x_0}=E_f^{x_0}+E_g^{x_0}$, and let $T^{x_0}$ be defined using
$d\mu=f(x)g(y)K(x-y)\,dx\,dy$. Set
$W_{\rm pr}^{x_0}=\int w_{x_0}(\mathcal H(u)+\mathcal F(v))$.
For every $\varepsilon>0$ there is $C_\varepsilon$, depending only on
$n,C_*,\varepsilon$, such that
\begin{equation}\label{eq:general-pressure}
 \overline W_{\rm pr}\le(n-2)\overline T
                 +\varepsilon\overline E+C_\varepsilon .
\end{equation}
\end{theorem}

\begin{proposition}\label{prop:pressure}
For the Lane--Emden system and every $\varepsilon>0$,
\begin{equation}\label{eq:pressure}
 a\overline W_f+b\overline W_g
 \le (n-2)\overline T+\varepsilon\overline E+C_\varepsilon .
\end{equation}
\end{proposition}

The proposition follows from Theorem~\ref{thm:monotone-pressure} with
$H(t)=t^q$ and $F(t)=t^p$, by Proposition~\ref{prop:mass}.
The interval inequality and the proof of the general estimate occupy
the next two sections.

\section{An inequality for intervals on rays}\label{sec:interval}

Fix a centre $x_0\in\R^n$ and two directions $\omega,\omega'\in\Sph$ with $\omega'\ne\omega$, and let $\theta\in(0,\pi]$ be the angle between them, $\cos\theta=\omega\cdot\omega'$. We parametrise the rays $x_0+(0,\infty)\omega$ and $x_0+(0,\infty)\omega'$ by the Emden--Fowler variable,
\[
 x=x_0+e^s\omega,\qquad y=x_0+e^{s'}\omega',\qquad s,s'\in\R,
\]
and put $t=s-s'$. Then $|x-y|^2=e^{s+s'}(2\cosh t-2\cos\theta)$, so that
\begin{equation}\label{eq:EF}
 K(x-y)=e^{-\frac{n-2}2(s+s')}\,\mathcal K(s,s'),\qquad
 \mathcal K(s,s')=c_n\bigl(2\cosh t-2\cos\theta\bigr)^{\frac{2-n}2}.
\end{equation}
The normalised kernel $\mathcal K$ depends on $s$ and $s'$ only through $t$; it is even in $t$ and nonincreasing in $|t|$, and
\[
 \partial_s\mathcal K=-\partial_{s'}\mathcal K=-(n-2)\,\frac{\sinh t}{2(\cosh t-\cos\theta)}\,\mathcal K .
\]
This is the structure of the radial problem on the cylinder $\R\times\Sph$ \cite{M90}; the same reduction to the radial case was used for polyharmonic problems in \cite{MPpos}. We also put
\[
 \mathcal D(s,s')=\frac{t\sinh t}{2(\cosh t-\cos\theta)}\ \ge0 .
\]
For a bounded interval $I=(s_-,s_+)$ put $\overline{\mathcal K}_I(s')=\frac12(\mathcal K(s_-,s')+\mathcal K(s_+,s'))$, the mean of $\mathcal K$ over the two endpoints of $I$, and for a bounded interval $J=(s'_-,s'_+)$ put $\overline{\mathcal K}_J(s)=\frac12(\mathcal K(s,s'_-)+\mathcal K(s,s'_+))$.

\begin{lemma}\label{lem:interval}
Let $I,J\subset\R$ be nonempty open intervals and $c_I,c_J\ge0$, with $I$ bounded if $c_I>0$ and $J$ bounded if $c_J>0$. Then
\begin{equation}\label{eq:interval}
 \int_{I\times J}(c_I+c_J)\mathcal K
 \le\int_{I\times J}\Bigl[c_I\overline{\mathcal K}_I+c_J\overline{\mathcal K}_J+\bigl((n-2)\min\{c_I,c_J\}\mathcal D+|c_I-c_J|\bigr)\mathcal K\Bigr],
\end{equation}
where the integrals are taken with respect to $ds\,ds'$, both sides are integrals of nonnegative functions with values in $[0,\infty]$, and the terms with $c_I=0$ or $c_J=0$ are read as zero.
\end{lemma}

\begin{proof}
If at most one coefficient is positive, then $|c_I-c_J|=c_I+c_J$ and \eqref{eq:interval} holds pointwise. Let both be positive, so that $I,J$ are bounded; let $\bar s_I,\bar s_J$ be their midpoints and $t_0=\bar s_I-\bar s_J$. Integrating by parts, $\int_I(\mathcal K-\overline{\mathcal K}_I)\,ds=-\int_I(s-\bar s_I)\partial_s\mathcal K\,ds$, and similarly in $s'$. Adding the two and using the formula for the derivatives,
\begin{align*}
 \int_{I\times J}(2\mathcal K-\overline{\mathcal K}_I-\overline{\mathcal K}_J)
 &=(n-2)\int_{I\times J}(t-t_0)\,\frac{\sinh t}{2(\cosh t-\cos\theta)}\,\mathcal K\\
 &=(n-2)\int_{I\times J}\mathcal D\mathcal K-(n-2)\,t_0\int_{I\times J}\frac{\sinh t}{2(\cosh t-\cos\theta)}\,\mathcal K ,
\end{align*}
where $\mathcal K$ depends only on $t=s-s'$. The image of the measure $ds\,ds'$ on $I\times J$ under $(s,s')\mapsto t$ has density $\rho(t)=|I\cap(J+t)|$ with respect to $dt$, and $\rho$ is a nonincreasing function of $|t-t_0|$. More explicitly, if $L=|I|$, $M=|J|$, and $d_t=|t-t_0|$, then
\[
 \rho(t)=\begin{cases}
 \min(L,M),&d_t\le |L-M|/2,\\
 (L+M)/2-d_t,&|L-M|/2<d_t<(L+M)/2,\\
 0,&d_t\ge(L+M)/2.
 \end{cases}
\]
This follows by translating the midpoint of $I$ to zero and
intersecting $(-L/2,L/2)$ with the interval of length $M$
centred at $t-t_0$. For $t>0$, the difference
$|t+t_0|^2-|t-t_0|^2=4tt_0$ determines which overlap is larger.

Hence $\rho(t)\ge\rho(-t)$ for $t>0$ when $t_0\ge0$,
and the reverse inequality holds when $t_0\le0$. Pairing $t$
with $-t$ in the odd function
$\sinh t\,\mathcal K/(2(\cosh t-\cos\theta))$, which is positive
for $t>0$, shows that the last integral, multiplied by $t_0$,
is nonnegative. Therefore
\[
 2A-B_I-B_J\le(n-2)Q,
\]
where
$A=\int_{I\times J}\mathcal K$,
$B_I=\int_{I\times J}\overline{\mathcal K}_I$,
$B_J=\int_{I\times J}\overline{\mathcal K}_J$, and
$Q=\int_{I\times J}\mathcal D\mathcal K$.
Suppose first that $c_I\ge c_J$, and put $d=c_I-c_J\ge0$.
Subtracting the left side of \eqref{eq:interval} from its right
side gives exactly
\[
 c_J\bigl(B_I+B_J+(n-2)Q-2A\bigr)+d B_I\ge0.
\]
The first term is nonnegative by the preceding inequality, and
the second is nonnegative because $d\ge0$ and
$\overline{\mathcal K}_I\ge0$. If $c_J\ge c_I$, the same
calculation gives
$c_I(B_I+B_J+(n-2)Q-2A)+(c_J-c_I)B_J\ge0$.
This proves \eqref{eq:interval}, including the coefficient
imbalance term, with no estimate of a signed endpoint defect
by its absolute value.
\end{proof}

The pairing of $t$ with $-t$ is the one-dimensional argument of \cite{OAI}; here it is applied along rays, where the Emden--Fowler variable makes the kernel invariant under translations.

For nearby points $\mathcal D$ approximates the squared cosine
of the angle between $x-y$ and the radial direction at $x$. We give
an elementary proof with explicit constants. Write
$\Delta=2(\cosh t-\cos\theta)$, so that $|x-y|^2=e^{s+s'}\Delta$ and
\begin{equation}\label{eq:Delta}
 \Delta=4\sinh^2(t/2)+4\sin^2(\theta/2)\ \ge\ t^2+\frac{4}{\pi^2}\theta^2,
\end{equation}
because $\sinh r\ge r$ for $r\ge0$ and $\sin r\ge 2r/\pi$ for
$0\le r\le\pi/2$. Since $(x-y)\cdot\omega=e^s-e^{s'}\cos\theta$,
\[
 D^{x_0}(x,y)=\frac{(e^s-e^{s'}\cos\theta)^2}{e^{s+s'}\Delta}
 =\frac{e^t-2\cos\theta+e^{-t}\cos^2\theta}{\Delta}
 =1-\frac{e^{-t}\sin^2\theta}{\Delta},
\]
where in the last step we used
$e^t-2\cos\theta+e^{-t}\cos^2\theta=\Delta-e^{-t}(1-\cos^2\theta)$.
Hence, using $t\sinh t=2t\sinh(t/2)\cosh(t/2)$ and
$\sin^2\theta=4\sin^2(\theta/2)-4\sin^4(\theta/2)$,
\[
 \Delta\,(\mathcal D-D^{x_0})=t\sinh t-\Delta+e^{-t}\sin^2\theta
 =A_1+A_2-A_3,
\]
with
\[
 A_1=2\sinh\tfrac t2\Bigl(t\cosh\tfrac t2-2\sinh\tfrac t2\Bigr),\qquad
 A_2=(e^{-t}-1)\sin^2\theta,\qquad
 A_3=4\sin^4\tfrac\theta2 .
\]
Let $|t|\le1$ and $0\le\theta\le1$. Comparing the power series,
\[
 t\cosh\tfrac t2-2\sinh\tfrac t2=\sum_{k\ge1}\frac{2k}{4^k(2k+1)!}\,t^{2k+1},
 \qquad\sum_{k\ge1}\frac{2k}{4^k(2k+1)!}=\frac1{12}+\frac1{480}+\dots<\frac1{11},
\]
and $|2\sinh(t/2)|\le2\sinh(1/2)|t|\le1.05\,|t|$, because
$r\mapsto\sinh r/r$ is increasing on $(0,\infty)$. Thus
$|A_1|\le t^4/10$. Next $|e^{-t}-1|\le(e-1)|t|$ and
$\sin^2\theta\le\theta^2$, so $|A_2|\le(e-1)\theta^2|t|$; and
$A_3\le\theta^4/4$. Dividing by the lower bounds $\Delta\ge t^2$ and
$\Delta\ge4\theta^2/\pi^2$ from \eqref{eq:Delta},
\[
 |\mathcal D-D^{x_0}|\le\frac{t^2}{10}+\frac{\pi^2(e-1)}4|t|+\frac{\pi^2}{16}\theta^2
 \le 5\bigl(|t|+\theta\bigr).
\]
Moreover, by \eqref{eq:Delta},
$0\le\mathcal D\le t\sinh t/(4\sinh^2(t/2))=\frac t2\coth\frac t2\le\cosh\frac t2\le\cosh\frac12<2$
for $|t|\le1$; here $\frac t2\coth\frac t2\le\cosh\frac t2$ because
$\sinh r\ge r$.

When the two radii are between $1$ and $2$,
\[
 |t|=\bigl|\log|x-x_0|-\log|y-x_0|\bigr|\le\bigl||x-x_0|-|y-x_0|\bigr|\le|x-y|,
\]
since $\log$ is $1$-Lipschitz on $[1,\infty)$, and
$|x-y|^2=(|x-x_0|-|y-x_0|)^2+4|x-x_0||y-x_0|\sin^2(\theta/2)\ge4\sin^2(\theta/2)\ge4\theta^2/\pi^2$,
so that $\theta\le\frac\pi2|x-y|$. Hence
$|t|+\theta\le3|x-y|$ on that annulus. We have proved
\begin{equation}\label{eq:Dcomp}
 |\mathcal D-D^{x_0}(x,y)|\le 5(|t|+\theta)\quad(|t|,\theta\le1),\qquad 0\le\mathcal D\le2\quad(|t|\le1).
\end{equation}

\section{Proof of the pressure estimate for monotone reactions}\label{sec:pressure}

Work under the hypotheses of Theorem~\ref{thm:monotone-pressure}. The
marginals of $\mu$ are $uf\,dx$ and $vg\,dy$ by the exact representations.
We first check the uniformity needed when the cutoff is translated.
For $|x_0|<\kappa$, $B_2(x_0)\subset B_{2+\kappa}$.
If $x\in B_{2+\kappa}$, $0<\ell\le1$, and $h$ is either source,
split the truncated potential into $y\in B_4$ and $y\notin B_4$.
The first piece is at most $c_n\ell^{2-n}\int_{B_4}h$.
For the second, $|x-y|\ge(1-(2+\kappa)/4)|y|$, so that
$K(x-y)\le CK(-y)$. The truncated bound at $x=0$, $\ell=1$,
in \eqref{eq:local} controls this piece. Thus the same tail
bound holds on $B_{2+\kappa}$, with a dimensional factor.
The mass on every cutoff support is controlled by the mass
on $B_4$. These two observations give
Lemma~\ref{lem:loc} and \eqref{eq:capdiff} at every centre
used in the average, with constants controlled by $C_*$.
Fix $\delta\in(0,1/4)$ and $P\ge1$. We use the close and far pairs
of Lemma~\ref{lem:loc} at each such centre.

\subsection{Truncations along rays}
The layers are the superlevel sets of $u$ and $v$ themselves, and the argument below is a one-dimensional form of the truncation method of De Giorgi and Stampacchia \cite{DG,St}: a level $\tau$ of $u$ is cut off by $(u-\tau)_+$, and the interaction is integrated against the truncations rather than against $u$. On $\{u>\tau\}$ one has $f\ge H(\tau)$, and on $\{v>\sigma\}$ one has
$g\ge F(\sigma)$. We use the potential levels so that both endpoints of
a retained component have the same value.

Fix $x_0$. For $x\ne x_0$ and $0<\tau<u(x)$, the set $\{r>0:u(x_0+r\omega^{x_0}_x)>\tau\}$ is open and contains $|x-x_0|$; let $(r_-,r_+)$ be its connected component containing $|x-x_0|$, with $0\le r_-<|x-x_0|<r_+\le\infty$, and let
\[
 I=I(x_0,x,\tau)=\{x_0+r\omega^{x_0}_x:\ r_-<r<r_+\}
\]
be the corresponding segment of the ray, of length $|I|=r_+-r_-$. Put
\[
 \chi_u(x_0,x,\tau)=\begin{cases}\inf_Iw_{x_0}, & \text{if } |I|<\infty\text{ and }|I|\le2\delta\inf_Id_{x_0},\\ 0,&\text{otherwise.}\end{cases}
\]
Since $I(x_0,x',\tau)=I(x_0,x,\tau)$ for every $x'\in I(x_0,x,\tau)$, the number $\chi_u(x_0,x,\tau)$ depends only on the segment and on $\tau$. In the same way, for $y\ne x_0$ and $0<\sigma<v(y)$, let $J=J(x_0,y,\sigma)$ be the segment of the ray through $y$ on which $v>\sigma$, and define $\chi_v(x_0,y,\sigma)$ by the same formula with $J$ in place of $I$. These functions are jointly measurable, and $0\le\chi_u\le w_{x_0}(x)$, $0\le\chi_v\le w_{x_0}(y)$. If $\chi_u(x_0,x,\tau)>0$, then $I$ lies in the annulus $1<|\cdot-x_0|<2$, where $w_{x_0}>0$, so $r_->0$, and its endpoints $x_\pm=x_0+r_\pm\omega^{x_0}_x$ satisfy
\begin{equation}\label{eq:endpoint}
 u(x_\pm)=\tau,\qquad (u-\tau)_+=0\ \text{at }x_\pm,
\end{equation}
by continuity of $u$ and maximality of $(r_-,r_+)$; in the same way $v(y_\pm)=\sigma$ at the endpoints $y_\pm$ of $J$. This is where the absence of weights is used: with a weight the endpoint values of $u$ would depend on the position of the endpoints and not only on the level. Along a segment with $\chi_u>0$ the Emden--Fowler variable $s=\log|x-x_0|$ varies by at most $|I|\le2\delta\inf_Id_{x_0}$, since $|x-x_0|>1$.

For the joint measurability assertion, write $r=|x-x_0|$
and parameterize the ray by distance. If $b>r$, the condition
$r_+>b$ is equivalent to positivity of the minimum of
$u(x_0+t\omega_x^{x_0})-\tau$ over $[r,b]$.
The minimum can be computed using
$t=r+(b-r)a$ with $a$ ranging over rational numbers in $[0,1]$,
including the endpoints. This is a countable infimum of measurable
functions. The left endpoint is treated with a compact segment
$[b,r]$, $0<b<r$, in the same way. Taking rational $b$ proves
measurability of both endpoints. The infima of $d_{x_0}$ and
$w_{x_0}$ on the component can be taken over rational ray
parameters between the two endpoints. Thus the retained weights
are measurable, including on components whose right endpoint
is infinite. This also justifies integration of the loss
over the levels and centres.

The levels are integrated against the measures on $(0,\infty)$
\[
 d\nu_H(\tau)=dH(\tau),\qquad d\nu_F(\sigma)=dF(\sigma),
\]
the Lebesgue--Stieltjes measures of $H$ and $F$, so that $\int_0^{u(x)}d\nu_H=f(x)$ and $\int_0^{v(y)}d\nu_F=g(y)$. The losses
\begin{align*}
 L_u(x_0)&=\int u(x)\int_0^{u(x)}\bigl(w_{x_0}(x)-\chi_u(x_0,x,\tau)\bigr)\,d\nu_H(\tau)\,dx,\\
 L_v(x_0)&=\int v(y)\int_0^{v(y)}\bigl(w_{x_0}(y)-\chi_v(x_0,y,\sigma)\bigr)\,d\nu_F(\sigma)\,dy
\end{align*}
are nonnegative and finite; they measure the part of the cutoff weight lost on the segments which are unbounded or too long. A single centre does not control them: for a radial solution the component of $\{u>\tau\}$ on the ray from the origin through $x$ reaches the origin. The average over the centres does.

\begin{lemma}\label{lem:loss}
For every $P\ge1$,
\[
 \int\vartheta(x_0)\bigl(L_u(x_0)+L_v(x_0)\bigr)\,dx_0\le\bigl(C\delta+C_\delta P^{-1}\bigr)\overline E+CP,
\]
where $C$ does not depend on $\delta,P$.
\end{lemma}

\begin{proof}
We treat $u$; the argument for $v$ is the same. Fix $x$ and $\tau\in(0,u(x))$. Only centres with $1<|x-x_0|<2$ contribute, since $w_{x_0}(x)=0$ otherwise. For such a centre write $d=d_{x_0}(x)$, $\ell=\delta d^m$, and $I=I(x_0,x,\tau)$. There are three cases.

If $H(\tau)<Pd^{-k}$ we use $w_{x_0}(x)-\chi_u\le w_{x_0}(x)\le Cd^{N-1}$.

If $H(\tau)\ge Pd^{-k}$ and $|I|\le\ell$, then $\inf_Id_{x_0}\ge(1-\delta)d$ and $|I|\le2\delta\inf_Id_{x_0}$, so $\chi_u=\inf_Iw_{x_0}$ and, by \eqref{eq:cutoff}, $w_{x_0}(x)-\chi_u\le C\delta d^{N-2+m}\le C\delta d^N$.

If $H(\tau)\ge Pd^{-k}$ and $|I|>\ell$, then one of the two segments $\{x\pm t\omega^{x_0}_x:0<t<\ell/2\}$ lies in $\{u>\tau\}\subset\{f\ge H(\tau)\}$. For $\lambda>0$ let $\Theta(\lambda)=\{\xi\in\Sph:\ u(x+t\xi)>\tau\text{ for }0<t<\lambda\}$. Polar integration about $x$ gives $\int_{B_\lambda(x)}f\ge\int_{\Theta(\lambda)}\int_0^\lambda H(\tau)\rho^{n-1}\,d\rho\,d\xi=\frac1n\,H(\tau)\lambda^n\,\mathcal H^{n-1}(\Theta(\lambda))$, and therefore, by \eqref{eq:local}, $\mathcal H^{n-1}(\Theta(\lambda))\le CH(\tau)^{-1}\lambda^{-n}$ for $\lambda\le1$. Split the centres according to the dyadic value of $d$: on $Z_j=\{x_0:2^{-j-1}<d_{x_0}(x)\le2^{-j}\}$ we have $\ell\ge\ell_j=\delta2^{-(j+1)m}$, and the centres of $Z_j$ in this case satisfy $\omega^{x_0}_x\in\pm\Theta(\ell_j/2)$. Since $x_0=x-\rho\,\omega^{x_0}_x$ with $1<\rho<2$, their measure is at most $\int_1^2\rho^{n-1}d\rho\cdot2\,\mathcal H^{n-1}(\Theta(\ell_j/2))=\frac{2(2^n-1)}n\,\mathcal H^{n-1}(\Theta(\ell_j/2))\le C\delta^{-n}2^{(j+1)mn}H(\tau)^{-1}$, and $H(\tau)^{-1}\le P^{-1}2^{-jk}$. With $w_{x_0}(x)\le C2^{-j(N-1)}$ and $k-mn=n+1$, the contribution of $Z_j$ to $\int\vartheta(x_0)(w_{x_0}(x)-\chi_u)\,dx_0$ is at most $C_\delta P^{-1}2^{-j(N+n)}$.

The directional bound used here follows by integrating
$t^{n-1}\,dt$ from $0$ to $\lambda$ along each admissible
direction. The sets of directions are measurable: the
condition of strict positivity for all $0<t<\lambda$ is the
intersection of the conditions that the minimum on each of
a countable exhaustion by compact subintervals is positive.
Also $B_\lambda(x)\subset B_4$ whenever $|x|<2+\kappa$
and $\lambda\le1$. The map from centres to their distances
and directions relative to $x$ has the polar volume element
$\rho^{n-1}\,d\rho\,d\omega$. On $1<\rho<2$ the radial factor
has a bounded integral, giving the stated conversion from
a bound on surface measure to a bound on centre measure.

Let $D^*=\max\{d_{x_0}(x):x_0\in\overline B_\kappa\}$, attained at $x_0^*$, and let $j^*$ be such that $2^{-j^*-1}<D^*\le2^{-j^*}$. Only $j\ge j^*$ occur, so the third case contributes at most $C_\delta P^{-1}(D^*)^{N+n}$. Since $d$ is $1$-Lipschitz, $d_{x_0}(x)\ge D^*/2$ on $B_{D^*/2}(x_0^*)$, whose intersection with $B_\kappa$ has measure at least $c\,(D^*)^n$; as $\eta\ge d^N$, we get $\bar\eta(x)\ge c\,(D^*)^{N+n}$. Hence the third case contributes at most $C_\delta P^{-1}\bar\eta(x)$, and the second at most $C\delta\int\vartheta(x_0)d_{x_0}(x)^N\,dx_0\le C\delta\bar\eta(x)$.

For the geometric lower bound on $\bar\eta$, if $D^*=0$
all the losses at this $x$ vanish. Otherwise take
$r_*=\min\{D^*/4,\kappa/2\}$ and
$z_*=(1-r_*/\kappa)x_0^*$. Then
$B_{r_*}(z_*)\subset B_\kappa\cap B_{D^*/2}(x_0^*)$ up to
the boundaries, because $|z_*-x_0^*|\le r_*$. Since
$D^*\le1$ and $\kappa$ is fixed, $r_*\ge cD^*$.
Integration of $d^N\ge(D^*/2)^N$ over this ball yields
the claimed power $N+n$. The dyadic exponent in the long
component estimate is
$-(N-1)+mn-k=-(N+n)$, so summing over $j\ge j^*$
indeed gives a constant times $(D^*)^{N+n}$.

Integrating in $d\nu_H(\tau)$: the levels of the first case have $\nu_H$-measure at most $Pd^{-k}$, so they contribute at most $CP\int\vartheta(x_0)d_{x_0}(x)^{N-1-k}dx_0\le CP$, since $N-1-k=n+1$; the other two cases give at most $(C\delta+C_\delta P^{-1})\bar\eta(x)f(x)$. Integrating against $u(x)\,dx$ over $B_3$ and using $\int_{B_3}u\le C$ we get $\int\vartheta L_u\le(C\delta+C_\delta P^{-1})\overline E_f+CP$.
\end{proof}

\subsection{Summation over the levels}
Fix $x_0$, levels $\tau,\sigma>0$, and two directions $\omega\ne\omega'$. The set $\{s:u(x_0+e^s\omega)>\tau\}$ is a disjoint union of open intervals, and so is $\{s':v(x_0+e^{s'}\omega')>\sigma\}$. To every pair formed by an interval $I$ of the first family and an interval $J$ of the second we apply Lemma~\ref{lem:interval}, in the parametrisation of Section~\ref{sec:interval}, with $c_I=\chi_u(x_0,x,\tau)$ for any $x=x_0+e^s\omega$, $s\in I$, and $c_J=\chi_v(x_0,y,\sigma)$ for any $y=x_0+e^{s'}\omega'$, $s'\in J$. In polar coordinates about $x_0$, by \eqref{eq:EF},
\[
 K(x-y)\,dx\,dy=a_n(s)a_n(s')\,\mathcal K(s,s')\,ds\,ds'\,d\omega\,d\omega',\qquad a_n(s)=e^{\frac{n+2}2s},
\]
where $d\omega$ is the surface measure; the set $\{\omega=\omega'\}$ is null. If $c_I=0$ or $c_J=0$, the inequality \eqref{eq:interval} holds pointwise, and it may be multiplied by $a_n(s)a_n(s')$. If both are positive, $I$ and $J$ lie in the annulus and the variable $s$ varies on $I$ by at most $2\delta d_I$, $d_I=\sup_Id_{x_0}$, and similarly on $J$; hence $a_n$ is constant on $I$ and on $J$ up to factors $1+C\delta d_I$ and $1+C\delta d_J$, and \eqref{eq:interval}, applied with the constant weight $\sup_Ia_n\,\sup_Ja_n$, gives
\begin{multline*}
 \int_{I\times J}(c_I+c_J)\,a_na_n'\,\mathcal K\le\bigl(1+C\delta(d_I+d_J)\bigr)\\
 \times\int_{I\times J}a_na_n'\Bigl[c_I\overline{\mathcal K}_I+c_J\overline{\mathcal K}_J+\bigl((n-2)\min\{c_I,c_J\}\mathcal D+|c_I-c_J|\bigr)\mathcal K\Bigr],
\end{multline*}
with $a_n=a_n(s)$, $a_n'=a_n(s')$. Here $d_I\le2d_{x_0}(x)$, $d_J\le2d_{x_0}(y)$, $c_I\le w_{x_0}(x)$ and $c_J\le w_{x_0}(y)$; the contribution of the extra factor $C\delta(d_I+d_J)$ is estimated in Lemma~\ref{lem:weightederrors}.

To make the transfer precise, consider a selected pair and
let $a_I$ and $a_J$ be the suprema of $a_n$ on the respective
intervals in the logarithmic coordinate. Because
$(\log a_n)'=(n+2)/2$, the oscillation bounds imply
\[
 a_n(s)a_n(s')\le a_Ia_J
 \le \exp(C\delta(d_I+d_J))a_n(s)a_n(s')
 \le (1+C'\delta(d_I+d_J))a_n(s)a_n(s').
\]
Majorize the left-hand integral by the one with constant
multiplier $a_Ia_J$.
Apply Lemma~\ref{lem:interval} with that multiplier and use
the upper bound on the constant multiplier relative to the
physical weight on each nonnegative term on the right.
If one coefficient is zero, use the pointwise inequality
with the physical weight and introduce no error factor.

Sum over all pairs $(I,J)$, integrate over $(\omega,\omega')\in\Sph\times\Sph$, and integrate in $d\nu_H(\tau)\,d\nu_F(\sigma)$ over $\tau<u(x)$, $\sigma<v(y)$. This amounts to integrating over $(x,y)\in\R^n\times\R^n$; Tonelli's theorem applies because every term is nonnegative. In the term with $c_I$ the integration in $d\nu_F(\sigma)$ over $\sigma<v(y)$ produces $g(y)$, and the integral of $g(y)K(x-y)$ in $y$ produces $u(x)$, because $u=K*g$; in the same way $v=K*f$ appears in the term with $c_J$. The left side becomes
\[
 U(x_0)=\int\!\!\int_0^{u(x)}\chi_u\,u(x)\,d\nu_H(\tau)\,dx+\int\!\!\int_0^{v(y)}\chi_v\,v(y)\,d\nu_F(\sigma)\,dy .
\]
\paragraph{Endpoint terms.}
Fix $x,\tau$ with $c_I=\chi_u>0$. In the unweighted endpoint
term, $c_I$, $s$, and each endpoint $s_\pm$ are independent
of $y,\sigma$. The integral in $\sigma$ therefore produces
$g(y)$. By \eqref{eq:EF} and the polar Jacobian,
\[
 a_n(s')\mathcal K(s_\pm,s')\,ds'\,d\omega'
 =e^{(n-2)s_\pm/2}K(x_\pm-y)\,dy .
\]
Integrating this against $g(y)$ gives
$e^{(n-2)s_\pm/2}u(x_\pm)=e^{(n-2)s_\pm/2}\tau$.
Returning to $dx=e^{ns}\,ds\,d\omega$ leaves the factor
\[
 \frac{a_n(s)e^{(n-2)s_\pm/2}}{e^{ns}}
 =e^{(n-2)(s_\pm-s)/2}=1+O(\delta d_I).
\]
The argument with $J$ integrates $f(x)$ and uses
$v(y_\pm)=\sigma$. Thus the two main endpoint terms sum to
\[
 V(x_0)=\int\!\!\int_0^{u(x)}\chi_u\,\tau\,d\nu_H(\tau)\,dx+\int\!\!\int_0^{v(y)}\chi_v\,\sigma\,d\nu_F(\sigma)\,dy ,
\]
up to an error at most $C\delta\int\!\int\chi_u\,d_{x_0}\,\tau\,d\nu_H\,dx+C\delta\int\!\int\chi_v\,d_{x_0}\,\sigma\,d\nu_F\,dy\le C\delta E^{x_0}$, since $\chi_u\,d_{x_0}\le Cw_{x_0}d_{x_0}\le C\eta_{x_0}$ and $\tau<u(x)$.

\paragraph{Radial term.}
Restrict first to selected pairs, since otherwise the
minimum of the two coefficients vanishes; then $1<|x-x_0|,|y-x_0|<2$.
Put $\ell(x)=\delta d_{x_0}(x)^m$ and call a selected pair close if
$|x-y|\le\ell(x)$ and far otherwise. On a close pair,
$|t|+\theta\le3|x-y|\le3\delta<1$ by the end of Section~\ref{sec:interval}
and $\delta<1/4$, so $|t|,\theta\le1$, and \eqref{eq:Dcomp} bounds
$|\mathcal D-D^{x_0}|$ by $15|x-y|\le15\delta d_{x_0}(x)^m$. Hence,
using $w_{x_0}\le Cd_{x_0}^{N-1}$ and $m\ge1$,
\[
 \min(\chi_u,\chi_v)|\mathcal D-D^{x_0}|
 \le C w_{x_0}(x)\delta d_{x_0}(x)^m
 \le C\delta\eta_{x_0}(x).
\]
After the level integrations this gives $C\delta E_f^{x_0}$.
On far pairs the difference is bounded by $\mathcal D+D^{x_0}\le2+1=3$ (on selected pairs $|t|\le\log2<1$) and
$|x-y|>\ell(x)$. The tail bound gives
\[
 C\int_{B_2(x_0)}f(x)w_{x_0}(x)\ell(x)^{2-n}\,dx
 \le C_\delta
\]
by the same nonnegative power $N-1-m(n-2)$ as in
Lemma~\ref{lem:loc}. The remaining contribution of $D^{x_0}$
is bounded by $T^{x_0}$ because $\min(\chi_u,\chi_v)\le w_{x_0}(x)$.

\paragraph{Coefficient difference and transfer errors.}
The extra factor $C\delta(d_I+d_J)$ is present only when both
components are selected. Lemma~\ref{lem:weightederrors}
bounds all contributions from this factor by
$C\delta E^{x_0}+C_\delta+C\delta(L_u(x_0)+L_v(x_0))$.
For the coefficient difference without that factor, use
\[
 |\chi_u-\chi_v|\le|w_{x_0}(x)-w_{x_0}(y)|+(w_{x_0}(x)-\chi_u)+(w_{x_0}(y)-\chi_v)
\]
This bounds the coefficient-difference term by $\int|w_{x_0}(x)-w_{x_0}(y)|\,d\mu+L_u(x_0)+L_v(x_0)$. Indeed, $w_{x_0}(x)-\chi_u(x_0,x,\tau)$ does not depend on $y$ and $\sigma$; integrating first in $d\nu_F(\sigma)$ over $\sigma<v(y)$, which gives $g(y)$, and then in $y$, which gives $(K*g)(x)=u(x)$, we obtain exactly $L_u(x_0)$, and in the same way the term with $w_{x_0}(y)-\chi_v$ gives $L_v(x_0)$. All quantities are finite, since $U$ and $V$ are bounded by $C\int w_{x_0}(fu+gv)$. Subtracting, and using \eqref{eq:capdiff}, the difference $U-V$ is the interaction integrated against the truncations,
\begin{equation}\label{eq:UV}
\begin{split}
 U(x_0)-V(x_0)&=\int\!\!\int_0^{u}\chi_u\,(u-\tau)_+\,d\nu_H(\tau)\,dx+\int\!\!\int_0^{v}\chi_v\,(v-\sigma)_+\,d\nu_F(\sigma)\,dy\\
 &\le(n-2)T^{x_0}+C\delta E^{x_0}+C_\delta+(1+C\delta)\bigl(L_u(x_0)+L_v(x_0)\bigr).
\end{split}
\end{equation}

\subsection{Recovering the primitives}
By Tonelli's theorem, for every $t\ge0$,
\begin{equation}\label{eq:layer}
 \int_0^\infty(t-\tau)_+\,dH(\tau)=\int_0^t H(s)\,ds=\mathcal H(t).
\end{equation}
Indeed $(t-\tau)_+=\int_0^t\mathbf1_{\{\tau<s\}}\,ds$.
After interchanging integrals the inner Stieltjes measure is
$H(s)-H(0)=H(s)$, since $H$ is continuous and $H(0)=0$.
The same identity holds for $F$. Replacing $\chi_u$ and $\chi_v$ by the
original cutoff in the truncation integrals costs at most $L_u+L_v$,
since $(u-\tau)_+\le u$ and $(v-\sigma)_+\le v$. Consequently
$W_{\rm pr}^{x_0}\le U(x_0)-V(x_0)+L_u(x_0)+L_v(x_0)$.
Insert \eqref{eq:UV}, average in $x_0$, and use Lemma~\ref{lem:loss} to give
\[
 \overline W_{\rm pr}\le(n-2)\overline T
       +(C\delta+C_\delta P^{-1})\overline E+C_{\delta,P}.
\]
The two choices must be made in this order. First choose
$\delta\in(0,1/4)$ to make $C\delta\le\varepsilon/2$.
With this fixed $\delta$, choose $P\ge1$ to make
$C_\delta/P\le\varepsilon/2$. The additive term includes
the low-level cost proportional to $P$, so it is absorbed
in $C_\varepsilon$ only after these choices. The leading
coefficient $n-2$ has not changed in either choice.

This proves \eqref{eq:general-pressure}. All constants use only the
dimension, the cutoff and the bounds in \eqref{eq:local}.

\section{Proof of Theorem \ref{thm:main}}\label{sec:proof}

Set
\[
 \sigma=\alpha+\beta+2-n.
\]
Using $a=1/(q+1)$, $b=1/(p+1)$ and
$\alpha(q+1)=\beta(p+1)=\alpha+\beta+2$, we have
\[
 a=\frac{\alpha}{\alpha+\beta+2},\qquad
 b=\frac{\beta}{\alpha+\beta+2}.
\]
It follows that
\[
 \gamma=n(a+b)-(n-2)
 =\frac{n(\alpha+\beta)}{\alpha+\beta+2}-(n-2)
 =\frac{2(\alpha+\beta+2-n)}{\alpha+\beta+2}
 =\frac{2\sigma}{\alpha+\beta+2}.
\]
The denominator is positive, so the subcritical hypothesis
\eqref{eq:sub}, equivalently $\gamma>0$, is equivalent to
$\sigma>0$.

Fix a positive solution. Insert the pressure estimate
\eqref{eq:pressure} into the averaged Rellich balance
\eqref{eq:exact}. The terms
$a\overline W_f+b\overline W_g$ and $(n-2)\overline T$
cancel with opposite signs. If the two error parameters are chosen
equal to $\varepsilon$, the result is
\[
 \left(\frac\gamma2-2\varepsilon\right)\overline E
 \le C_\varepsilon.
\]
Choose $\varepsilon=\gamma/8$. Then
$(\gamma/4)\overline E\le C_{\gamma/8}$, and hence
$\overline E$ is bounded by a constant depending only on
$n,p,q$ and the fixed cutoff. Since $\bar\eta=1$ on
$B_{1-\kappa}=B_{7/8}$, this proves
\[
 \int_{B_{7/8}}(u^{q+1}+v^{p+1})\,dx\le C
\]
for every positive classical solution, with the same constant
for all such solutions.

For each $R>0$, the rescaled pair \eqref{eq:dil} is again a
positive classical solution of \eqref{eq:LE}. Applying the same
uniform estimate to $(u_R,v_R)$ and changing variables $y=Rx$
in the integral gives, by \eqref{eq:energyscaling},
\[
 R^\sigma\int_{B_{7R/8}}(u^{q+1}+v^{p+1})\,dy\le C,
 \qquad
 \int_{B_{7R/8}}(u^{q+1}+v^{p+1})\,dy\le CR^{-\sigma}.
\]
Because $\sigma>0$, the right side tends to zero as $R\to\infty$.
Fix $r_*>0$. Positivity and continuity imply
\[
 0<\int_{B_{r_*}}(u^{q+1}+v^{p+1})\,dy<\infty.
\]
For every $R\ge8r_*/7$, the inclusion
$B_{r_*}\subset B_{7R/8}$ then gives
\[
 0<\int_{B_{r_*}}(u^{q+1}+v^{p+1})\,dy
 \le CR^{-\sigma}\longrightarrow0,
\]
which is impossible. This proves Theorem~\ref{thm:main}.

\section{A Liouville theorem for monotone reactions}\label{sec:monotone}

\begin{theorem}\label{thm:monotone-liouville}
Let $n\ge3$, and let $F,H$ be as in Theorem~\ref{thm:monotone-pressure}.
Assume that for some $p,q>0$ with $pq>1$ and $c>0$,
\[
 F(t)\ge c t^p,\qquad H(t)\ge c t^q\qquad(t>0).
\]
Suppose there are $a_0,b_0>0$ such that
\begin{equation}\label{eq:primitive-gap}
 \mathcal H(t)\ge a_0 tH(t),\qquad
 \mathcal F(t)\ge b_0 tF(t),\qquad n(a_0+b_0)>n-2
 \qquad(t>0).
\end{equation}
There do not exist positive functions $u,v\in C^2(\R^n)$ satisfying
\[
 -\Delta u=F(v),\qquad -\Delta v=H(u)
\]
pointwise on $\R^n$.
\end{theorem}

\begin{proof}
Assume for contradiction that positive functions
$u,v\in C^2(\R^n)$ satisfy the two equations pointwise on $\R^n$.
Write
\[
 f(x)=H(u(x)),\qquad g(x)=F(v(x)).
\]
Because $F,H$ are continuous and $u,v$ are continuous, $f,g$ are
continuous; because the reactions are nonnegative, $f,g\ge0$.
The equations say $-\Delta u=g$ and $-\Delta v=f$.

\smallskip
\noindent\emph{Step 1: exact potentials.}
Apply Lemma~\ref{lem:green-exhaustion} to $u$ and $v$:
\[
 u=c_u+K*g,\qquad v=c_v+K*f,\qquad c_u,c_v\ge0,
\]
with both potentials finite pointwise. If $c_u>0$, then
$u(x)\ge c_u$ for every $x$, and the lower power bound for $H$
gives $f(x)=H(u(x))\ge c c_u^q$. Hence
\[
 v(x)\ge c c_u^q\int_{\R^n}K(x-y)\,dy=\infty,
\]
since the radial integral of $K$ at infinity is a constant times
$\int_1^\infty r\,dr$. This contradicts the finiteness of $v(x)$.
Thus $c_u=0$. If $c_v>0$, then
$g(x)=F(v(x))\ge c c_v^p$ everywhere, and the representation of
$u$ yields the same contradiction. Consequently
\begin{equation}\label{eq:monotone-exact-potential}
 u=K*g,\qquad v=K*f\quad\hbox{pointwise on }\R^n.
\end{equation}

\smallskip
\noindent\emph{Step 2: uniform source masses on all balls.}
For a ball $B_R(z)$ set
\[
 M_f(R,z)=\int_{B_R(z)}f,\qquad
 M_g(R,z)=\int_{B_R(z)}g.
\]
The exact positive-potential representations imply, for all
$x\in B_R(z)$,
\[
 u(x)\ge c_n(2R)^{2-n}M_g(R,z),\qquad
 v(x)\ge c_n(2R)^{2-n}M_f(R,z).
\]
Using $H(t)\ge ct^q$ and integrating the first lower bound for
$u$ through $f=H(u)$, and using $F(t)\ge ct^p$ through $g=F(v)$,
gives the explicit inequalities
\[
 M_f(R,z)\ge C_1R^{\,n-q(n-2)}M_g(R,z)^q,\qquad
 M_g(R,z)\ge C_2R^{\,n-p(n-2)}M_f(R,z)^p,
\]
where $C_1=c\,|B_1|\,(2^{2-n}c_n)^q$ and $C_2=c\,|B_1|\,(2^{2-n}c_n)^p$; for instance, on $B_R(z)$ one has $f=H(u)\ge c\,u^q\ge c\,(2^{2-n}c_n)^qR^{-q(n-2)}M_g(R,z)^q$, and integration over $B_R(z)$, of measure $|B_1|R^n$, gives the first inequality.
To obtain estimates invariant under the natural power scaling,
define
\[
 u_R(x)=R^\alpha u(Rx),\qquad v_R(x)=R^\beta v(Rx),
 \quad
 \alpha=\frac{2(p+1)}{pq-1},\quad
 \beta=\frac{2(q+1)}{pq-1}.
\]
The associated reactions are
\[
 F_R(t)=R^{\alpha+2}F(R^{-\beta}t),\qquad
 H_R(t)=R^{\beta+2}H(R^{-\alpha}t).
\]
A direct chain-rule calculation verifies
$-\Delta u_R=F_R(v_R)$ and $-\Delta v_R=H_R(u_R)$:
the powers of $R$ on the right are respectively
$p\beta=\alpha+2$ and $q\alpha=\beta+2$. Moreover
\[
 F_R(t)\ge cR^{\alpha+2-p\beta}t^p=ct^p,\qquad
 H_R(t)\ge cR^{\beta+2-q\alpha}t^q=ct^q.
\]
Thus the constants in the ball estimates at radius one are the
same for every translated and rescaled pair. At radius one those
inequalities read
\[
 m_f\ge C_1m_g^q,\qquad m_g\ge C_2m_f^p,
\]
where $m_f,m_g$ are the two source masses in any unit ball for
the rescaled system. Substitution gives
$m_f\ge C_1C_2^q m_f^{pq}$ and
$m_g\ge C_2C_1^p m_g^{pq}$. Positivity and $pq>1$ therefore give
uniform upper bounds for both unit-ball masses.

The source of $u_R$ is
$F_R(v_R(x))=R^{\alpha+2}g(Rx)$, and the source of $v_R$ is
$H_R(u_R(x))=R^{\beta+2}f(Rx)$. Changing variables $y=Rx$
in their unit-ball integrals yields
\[
 \int_{B_1}H_R(u_R)\,dx
 =R^{\beta+2-n}\int_{B_R}f(y)\,dy,\qquad
 \int_{B_1}F_R(v_R)\,dx
 =R^{\alpha+2-n}\int_{B_R}g(y)\,dy.
\]
The unit-ball bounds, applied with arbitrary centre before scaling,
give the uniform source-mass estimates
\begin{equation}\label{eq:monotone-mass}
 \int_{B_R(z)}f\le C R^{n-2-\beta},\qquad
 \int_{B_R(z)}g\le C R^{n-2-\alpha}.
\end{equation}
The constant depends only on $n,p,q,c$, not on $u,v,z,R$.

\smallskip
\noindent\emph{Step 3: the local and truncated-potential hypotheses.}
We verify rather than assume the bounds needed in
Theorem~\ref{thm:monotone-pressure}. Fix any one of the translated
and rescaled systems and let $h$ denote one of its two sources.
For $h=H_R(u_R)$ set $\lambda=\beta$; for $h=F_R(v_R)$ set
$\lambda=\alpha$. Estimate \eqref{eq:monotone-mass} holds for this
pair with the same constant. If $x\in B_4$, then on the annuli
$2^j\le|y|<2^{j+1}$, $j\ge3$, one has $|x-y|\ge|y|/2$, so
\[
 \int_{2^j\le|y|<2^{j+1}}K(x-y)h(y)\,dy
 \le C2^{-j(n-2)}\int_{B_{2^{j+1}}}h
 \le C2^{-j\lambda}.
\]
The sum over $j$ converges since $\lambda>0$, uniformly in $x$
and the rescaled solution. On the near region, Tonelli gives
\[
 \int_{B_4}\int_{B_8}K(x-y)h(y)\,dy\,dx
 \le\left(\int_{B_{12}}K(z)\,dz\right)\int_{B_8}h\le C;
\]
the kernel integral is finite because in polar coordinates its
radial integrand is $c_n|\Sph|r\,dr$. This proves the local
$L^1$ bound for the potential. The source $L^1(B_4)$ bound follows
directly from \eqref{eq:monotone-mass}.

For $x\in B_2$ and $0<\ell\le1$, split the truncated potential
at $|y|=8$. On $B_8\cap\{|x-y|\ge\ell\}$,
$K(x-y)\le c_n\ell^{2-n}$, and the mass on $B_8$ is bounded.
On $|y|>8$, the preceding annular series is bounded by a constant,
which is at most that same constant times $\ell^{2-n}$ because
$\ell^{2-n}\ge1$. Thus both the source masses and the truncated
potentials in \eqref{eq:local} have a common solution-independent
bound for every rescaled pair. The exact representations
\eqref{eq:monotone-exact-potential} also persist under rescaling:
indeed, with $y=Rz$, $dy=R^n\,dz$ and $K(Rx-Rz)=R^{2-n}K(x-z)$,
\[
 u_R(x)=R^\alpha\int K(Rx-y)g(y)\,dy=\int K(x-z)\,R^{\alpha+2}g(Rz)\,dz
 =\int K(x-z)\,F_R(v_R(z))\,dz,
\]
because $F_R(v_R(z))=R^{\alpha+2}F(R^{-\beta}R^\beta v(Rz))=R^{\alpha+2}g(Rz)$;
the same computation gives $v_R=K*H_R(u_R)$. Therefore the hypotheses of the
general pressure estimate are satisfied uniformly for the whole
family of rescalings.

\smallskip
\noindent\emph{Step 4: the averaged Rellich balance for the
nonlinear primitives.}
Let
\[
 \mathcal H(t)=\int_0^tH(s)\,ds,\qquad
 \mathcal F(t)=\int_0^tF(s)\,ds,
\]
and, for a centre $x_0$, write
\[
 P_\eta^{x_0}
 =\int_{\R^n}\eta_{x_0}(x)
       \bigl(\mathcal H(u(x))+\mathcal F(v(x))\bigr)\,dx .
\]
All these integrals over compact supports are finite by continuity.
The first marginal of the interaction measure is $uf\,dx$ and the
second is $vg\,dy$, exactly as in \eqref{eq:partial}; here this follows
from \eqref{eq:monotone-exact-potential}.

For clarity, the kernel virial identity used below is valid for
any continuous sources with the exact Newtonian representations.
Differentiating those representations gives
\[
 \begin{aligned}
 \nabla u(x)&=\int_{\R^n}\nabla K(x-y)g(y)\,dy,\\
 \nabla v(y)&=\int_{\R^n}\nabla K(y-x)f(x)\,dx,\\
 \nabla K(z)&=-(n-2)\frac{z}{|z|^2}K(z).
 \end{aligned}
\]
Near $x=y$, the derivative kernel is bounded by
$C|x-y|^{1-n}$, whose integral on a ball of radius $\varepsilon$
is $C\varepsilon$; the sources are bounded on compact sets.
For $|x-y|\ge1$, the estimate
$|\nabla K(x-y)|\le(n-2)K(x-y)$ and the truncated-potential bound
in \eqref{eq:local} control the tails locally uniformly in $x$.
Thus differentiation is valid in distributions and the resulting
continuous convolution is the classical gradient. The double
integrals obtained after multiplication by $f(x)X_{x_0}(x)$ or
$g(y)X_{x_0}(y)$ are absolutely convergent: the near part uses
local boundedness of both sources and the local integrability of
$|z|^{1-n}$, and the far part uses the truncated-potential bound
together with the finite source mass on the compact support of
$X_{x_0}$. Fubini's theorem therefore applies. Substituting the
gradient formulae and exchanging $x,y$ in the second integral gives
\[
 -\int f X_{x_0}\cdot\nabla u-\int g X_{x_0}\cdot\nabla v
 =(n-2)\int\Phi^{x_0}\,d\mu.
\]
The chain rule
$\nabla(\mathcal H(u))=H(u)\nabla u=f\nabla u$ and
$\nabla(\mathcal F(v))=F(v)\nabla v=g\nabla v$ gives
\[
 -\int f X_{x_0}\cdot\nabla u
 -\int g X_{x_0}\cdot\nabla v
 =\int(\operatorname{div}X_{x_0})
       \bigl(\mathcal H(u)+\mathcal F(v)\bigr).
\]
Since $\operatorname{div}X_{x_0}=n\eta_{x_0}-w_{x_0}$, the
right side is $nP_\eta^{x_0}-W_{\rm pr}^{x_0}$. Comparing the
chain-rule integration by parts with the kernel identity just
proved gives
$nP_\eta^{x_0}-W_{\rm pr}^{x_0}=(n-2)\int\Phi^{x_0}\,d\mu$.
By the marginal identities,
\[
 \int\Phi^{x_0}\,d\mu
   =E_f^{x_0}-T^{x_0}+Q^{x_0},
 \qquad
 E_f^{x_0}=\int\eta_{x_0}uH(u),
\]
where
$Q^{x_0}=\int(\Phi^{x_0}-\eta_{x_0}(x)+w_{x_0}(x)D^{x_0})\,d\mu$.
Consequently the exact identity is
\[
 nP_\eta^{x_0}-(n-2)E_f^{x_0}
 =W_{\rm pr}^{x_0}-(n-2)T^{x_0}+(n-2)Q^{x_0}.
\]
Average it over $x_0\in B_\kappa$ with density
$\vartheta=|B_\kappa|^{-1}\mathbf1_{B_\kappa}$.
Theorem~\ref{thm:monotone-pressure} bounds the first two terms on
the right by $\varepsilon\overline E+C_\varepsilon$, and
Lemma~\ref{lem:loc} bounds $|\overline Q|$ by another arbitrarily
small multiple of $\overline E$ plus a constant. The primitive
hypotheses give
$\overline P_\eta\ge a_0\overline E_f+b_0\overline E_g$.
It follows that for every $\varepsilon>0$,
\begin{equation}\label{eq:monotone-coeff-bound}
 c_f\overline E_f+c_g\overline E_g
 \le\varepsilon\overline E+C_\varepsilon,\qquad
 c_f=na_0-(n-2),\quad c_g=nb_0.
\end{equation}
The localization estimate also gives, for every $\varepsilon>0$,
\begin{equation}\label{eq:monotone-marginal-balance}
 |\overline E_f-\overline E_g|
 \le\varepsilon\overline E+C_\varepsilon.
\end{equation}

We spell out the absorption, including the possibility that $c_f$
is negative. Set $c_\Sigma=c_f+c_g=n(a_0+b_0)-(n-2)>0$ and
$c_\Delta=c_f-c_g$. The elementary identity
\[
 c_f\overline E_f+c_g\overline E_g
 =\frac{c_\Sigma}{2}\overline E
  +\frac{c_\Delta}{2}(\overline E_f-\overline E_g)
\]
and \eqref{eq:monotone-coeff-bound}--\eqref{eq:monotone-marginal-balance}
imply, with independently chosen error parameters
$\varepsilon_1,\varepsilon_2>0$,
\[
 \frac{c_\Sigma}{2}\overline E
 \le\left(\varepsilon_1+\frac{|c_\Delta|}{2}\varepsilon_2\right)
       \overline E+C_{\varepsilon_1,\varepsilon_2}.
\]
Choose $\varepsilon_1=c_\Sigma/8$ and, if $c_\Delta\ne0$,
choose $\varepsilon_2=c_\Sigma/(4|c_\Delta|)$; if $c_\Delta=0$,
choose any positive $\varepsilon_2$, for example $c_\Sigma/8$.
The total coefficient on the right is at most $c_\Sigma/4$.
Subtracting it leaves
$(c_\Sigma/4)\overline E\le C_{\varepsilon_1,\varepsilon_2}$.
Thus the averaged energy $\overline E$ is bounded by a constant
independent of the solution and of the rescaling.

\smallskip
\noindent\emph{Step 5: scaling the primitive gap and obtaining the
contradiction.}
For the rescaled reactions above, their primitives are
\[
 \mathcal H_R(t)
 =\int_0^tH_R(s)\,ds
 =R^{\beta+2+\alpha}\mathcal H(R^{-\alpha}t),
 \qquad
 \mathcal F_R(t)
 =R^{\alpha+2+\beta}\mathcal F(R^{-\beta}t).
\]
For example, the change of variable $\xi=R^{-\alpha}s$ gives
the first formula. It also gives
\[
 tH_R(t)=R^{\beta+2+\alpha}
       (R^{-\alpha}t)H(R^{-\alpha}t).
\]
Thus $\mathcal H(t)\ge a_0tH(t)$ implies
$\mathcal H_R(t)\ge a_0tH_R(t)$, and the corresponding inequality
for $\mathcal F_R$ is preserved in the same way. The lower power
bounds are preserved as shown in Step~2. Hence every step above,
including the energy bound, applies to $(u_R,v_R)$ with the same
constant for every $R>0$.

We next derive the power-scaling exponent. Since $\mathcal H'=H$
and $\mathcal H(t)\ge a_0tH(t)>0$ for $t>0$,
\[
 \frac{d}{dt}\log\mathcal H(t)
 =\frac{H(t)}{\mathcal H(t)}
 \le\frac{1}{a_0t}.
\]
Integrating from $1$ to $t\ge1$ yields
$\mathcal H(t)\le\mathcal H(1)t^{1/a_0}$. On the other hand,
$H(s)\ge cs^q$ and integration from $0$ to $t$ give
$\mathcal H(t)\ge c t^{q+1}/(q+1)$. These two inequalities for
all large $t$ force $q+1\le1/a_0$, or
$a_0\le1/(q+1)$. Applying the same argument to $\mathcal F$
gives $b_0\le1/(p+1)$. Therefore
\[
 \frac1{p+1}+\frac1{q+1}
 \ge a_0+b_0>\frac{n-2}{n}.
\]
In particular $pq>1$ is already assumed and the power exponents
$\alpha,\beta$ in \eqref{eq:dil} are positive. A direct calculation
using their definitions yields
\[
 \alpha+\beta+2
 =\frac{2(p+1)(q+1)}{pq-1},\qquad
 \alpha+\beta+2-n
 =\frac{2(p+1)(q+1)}{pq-1}-n>0,
\]
where the last inequality is equivalent to the strict inequality
just obtained: after multiplying by $n(p+1)(q+1)>0$, the difference
has the sign of
$n(p+q+2)-(n-2)(p+1)(q+1)$, which is positive precisely when
$n\bigl((p+1)^{-1}+(q+1)^{-1}\bigr)>n-2$.

Because $\bar\eta=1$ on $B_{7/8}$, the uniform energy bound for
$(u_R,v_R)$ gives
\[
 \int_{B_{7/8}}
   \bigl(u_RH_R(u_R)+v_RF_R(v_R)\bigr)\,dx\le C.
\]
Using the definitions of the rescaled reactions and then setting
$y=Rx$, we obtain
\[
 \int_{B_{7/8}}u_RH_R(u_R)\,dx
 =R^{\alpha+\beta+2-n}
   \int_{B_{7R/8}}u(y)H(u(y))\,dy,
\]
and the same scaling factor multiplies the $vF(v)$ term. Hence
\[
 \int_{B_{7R/8}}\bigl(uH(u)+vF(v)\bigr)\,dy
 \le C R^{\,n-\alpha-\beta-2}\longrightarrow0
 \quad\text{as }R\to\infty.
\]
Fix any $r_*>0$. The integrand is continuous and strictly positive,
so its integral on $B_{r_*}$ is a fixed positive number. For all
$R\ge8r_*/7$, $B_{r_*}\subset B_{7R/8}$, whence
\[
 0<\int_{B_{r_*}}\bigl(uH(u)+vF(v)\bigr)\,dy
 \le C R^{\,n-\alpha-\beta-2}\longrightarrow0,
\]
a contradiction. Therefore the asserted positive classical entire
solution does not exist.
\end{proof}

\begin{corollary}[Sums of powers]\label{cor:mixed-powers}
Let $n\ge3$, $0<p\le r$, $0<q\le s$, $pq>1$, and let $A,B>0$.
If $1/(r+1)+1/(s+1)>(n-2)/n$, there is no positive classical entire
solution of
\[
 -\Delta u=v^p+A v^r,\qquad -\Delta v=u^q+B u^s.
\]
\end{corollary}

\begin{proof}
Define
$F(t)=t^p+At^r$ and $H(t)=t^q+Bt^s$ for $t\ge0$.
They are continuous, nondecreasing, vanish at zero, and satisfy
$F(t)\ge t^p$ and $H(t)\ge t^q$. Thus the lower-power hypotheses
hold with $c=1$. Their primitives are
\[
 \mathcal F(t)=\frac{t^{p+1}}{p+1}
                  +A\frac{t^{r+1}}{r+1},\qquad
 \mathcal H(t)=\frac{t^{q+1}}{q+1}
                  +B\frac{t^{s+1}}{s+1}.
\]
Since $p\le r$, one has $(p+1)^{-1}\ge(r+1)^{-1}$, and hence
\[
 \mathcal F(t)\ge\frac{t^{p+1}+At^{r+1}}{r+1}
              =\frac{tF(t)}{r+1}.
\]
Likewise $q\le s$ gives
$\mathcal H(t)\ge tH(t)/(s+1)$. We may therefore take
$b_0=1/(r+1)$ and $a_0=1/(s+1)$ in
\eqref{eq:primitive-gap}; the strict inequality in the corollary
is exactly the required gap. Theorem~\ref{thm:monotone-liouville}
rules out positive $C^2(\R^n)$ solutions satisfying the displayed
system pointwise on $\R^n$.
\end{proof}

\begin{corollary}[Upper bounds on logarithmic slopes]\label{cor:elasticity}
Assume the lower power bounds of Theorem~\ref{thm:monotone-liouville}.
Suppose that the continuous nondecreasing reactions $F,H$ are locally
absolutely continuous on $(0,\infty)$ and satisfy
\[
 tF'(t)\le rF(t),\qquad tH'(t)\le sH(t)\qquad\text{for a.e. }t>0
\]
for some $r,s\ge0$. If $1/(r+1)+1/(s+1)>(n-2)/n$,
the system has no positive classical entire solution.
\end{corollary}

\begin{proof}
On any compact interval $[\varepsilon,M]\subset(0,\infty)$,
local absolute continuity and the product rule give, almost
everywhere,
\[
 \frac{d}{dt}\bigl(t^{-r}F(t)\bigr)
 =t^{-r-1}\bigl(tF'(t)-rF(t)\bigr)\le0.
\]
An absolutely continuous function whose derivative is nonpositive
almost everywhere is nonincreasing; letting $\varepsilon\downarrow0$
shows that for $0<\xi<t$,
$\xi^{-r}F(\xi)\ge t^{-r}F(t)$, or
$F(\xi)\ge(\xi/t)^rF(t)$. Integrating in $\xi$ gives
\[
 \mathcal F(t)=\int_0^tF(\xi)\,d\xi
 \ge t^{-r}F(t)\int_0^t\xi^r\,d\xi
 =\frac{tF(t)}{r+1},
\]
where the integral is finite because $r\ge0$. Applying the same
calculation to $H$ yields
$\mathcal H(t)\ge tH(t)/(s+1)$. These are precisely the primitive
lower bounds in \eqref{eq:primitive-gap} with
$b_0=1/(r+1)$ and $a_0=1/(s+1)$. The assumed strict inequality
for their sum therefore gives the hypotheses of
Theorem~\ref{thm:monotone-liouville}.
\end{proof}

For example, take $F(t)=t^p\exp(\lambda t/(1+t))$ and
$H(t)=t^q\exp(\mu t/(1+t))$, with $p,q>0$, $pq>1$ and
$\lambda,\mu\ge0$, and extend both reactions by zero at the origin.
The lower bounds follow from the exponential factors being at least one.
The logarithmic slopes are $p+\lambda t/(1+t)^2$ and
$q+\mu t/(1+t)^2$, so both reactions are increasing and one may take
$r=p+\lambda/4$ and $s=q+\mu/4$ in Corollary~\ref{cor:elasticity}.
Hence there is no positive classical entire solution provided
\[
 \frac1{p+1+\lambda/4}+\frac1{q+1+\mu/4}>\frac{n-2}n .
\]

\begin{remark}[The scalar case]\label{rem:scalar}
If $u$ is a positive classical solution of $-\Delta u=F(u)$ in $\R^n$,
then $(u,u)$ solves the system of Theorem~\ref{thm:monotone-liouville}
with $H=F$. Hence that theorem contains the following scalar statement:
if $F$ is continuous and nondecreasing, $F(0)=0$, $F(t)\ge ct^p$ with
$p>1$, and $\mathcal F(t)\ge a_0tF(t)$ for $t>0$ with $2na_0>n-2$, then
$-\Delta u=F(u)$ has no positive classical solution in $\R^n$. The
hypothesis is a uniform Pohozaev-type subcriticality condition,
$2n\mathcal F(t)-(n-2)tF(t)\ge(2na_0-(n-2))\,tF(t)>0$, together with
monotonicity of $F$ and a lower power bound; no monotonicity of
$F(t)t^{-(n+2)/(n-2)}$ is assumed, in contrast with classical
scalar Liouville theorems such as those of \cite{GS,SZ02}. Monotonicity of $F$ is used
in an essential way in Section~\ref{sec:pressure}: it gives
$f\ge H(\tau)$ on $\{u>\tau\}$, and it makes the level measures
$d\nu_H$, $d\nu_F$ nonnegative.
\end{remark}

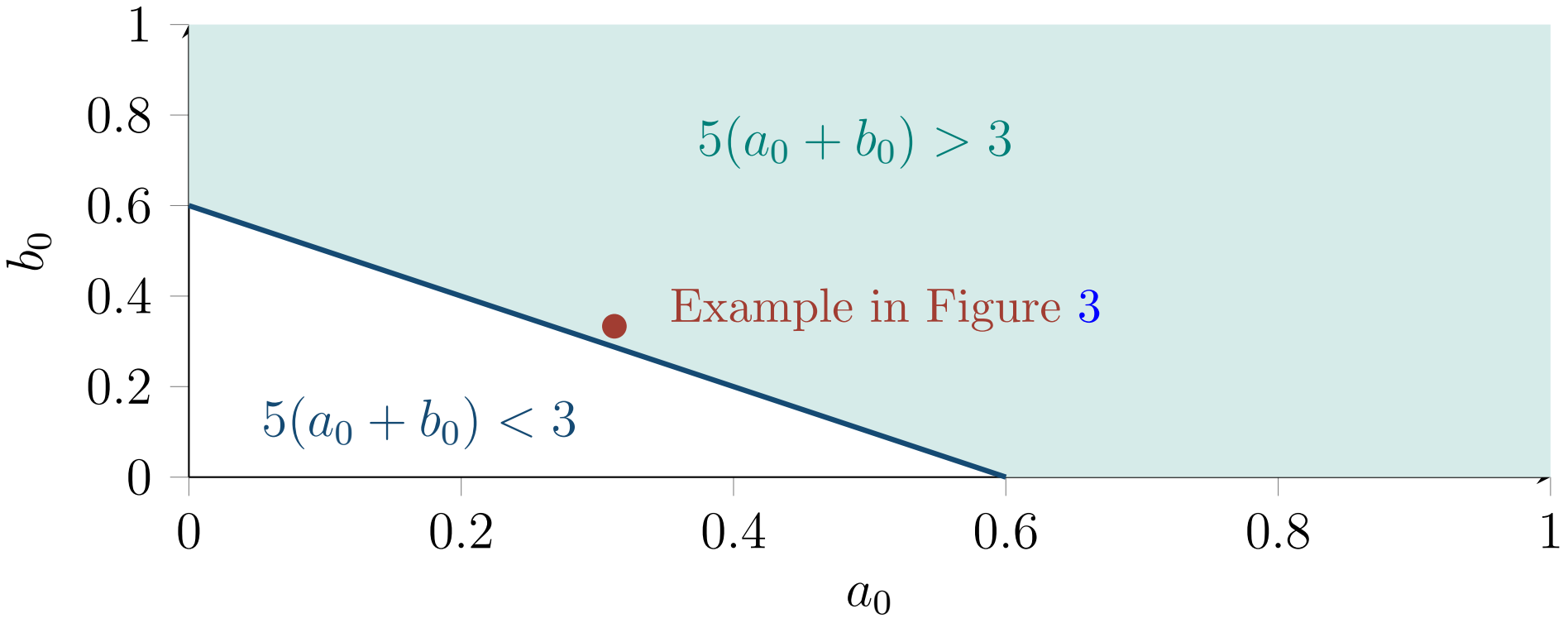
\begin{figure}[tbp]
\centering
\begin{tikzpicture}
\begin{axis}[
 width=.78\textwidth,height=5.2cm,xmin=0,xmax=1,ymin=0,ymax=1,
 xlabel={$a_0$},ylabel={$b_0$},axis lines=left,
 xtick={0,.2,.4,.6,.8,1},ytick={0,.2,.4,.6,.8,1},
 tick align=outside,clip=false]
\addplot[draw=none,fill=rellichturquoise!16] coordinates
 {(0,.6) (.6,0) (1,0) (1,1) (0,1)} -- cycle;
\addplot[rellichblue,very thick] coordinates {(0,.6) (.6,0)};
\addplot[only marks,mark=*,mark size=2.6pt,rellichred]
 coordinates {(.3125,.333333)};
\node[anchor=west,text=rellichturquoise] at (axis cs:.36,.74)
 {$5(a_0+b_0)>3$};
\node[anchor=west,text=rellichblue] at (axis cs:.04,.12)
 {$5(a_0+b_0)<3$};
\node[anchor=west,text=rellichred,font=\small] at (axis cs:.34,.37)
 {Example in Figure~\ref{fig:mixed-ratios}};
\end{axis}
\end{tikzpicture}
\caption{The Rellich gap in dimension $n=5$. The boundary is
$a_0+b_0=3/5$. The shaded region gives a positive gap in
Theorem~\ref{thm:monotone-liouville}.}
\label{fig:rellich-half-plane}
\end{figure}

\begin{figure}[tbp]
\centering
\begin{tikzpicture}
\begin{axis}[
 width=.86\textwidth,height=5.5cm,xmin=-4,xmax=4,ymin=.295,ymax=.414,
 xlabel={$\log_{10}t$},ylabel={Primitive ratio},axis lines=left,
 tick align=outside,grid=major,grid style={gray!18},
 legend style={at={(.025,.055)},anchor=south west,draw=none,
 fill=white,font=\small},samples=121,domain=-4:4]
\addplot[rellichblue,very thick] {1/3+(1/2.5-1/3)/(1+10^(.5*x))};
\addlegendentry{$\mathcal F(t)/(tF(t))$}
\addplot[rellichturquoise,very thick,dash pattern=on 6pt off 2pt]
 {1/3.2+(1/2.5-1/3.2)/(1+10^(.7*x))};
\addlegendentry{$\mathcal H(t)/(tH(t))$}
\addplot[rellichblue,densely dotted,forget plot] {1/3};
\addplot[rellichturquoise,densely dotted,forget plot] {1/3.2};
\end{axis}
\end{tikzpicture}
\caption{Primitive ratios for $F(t)=t^{3/2}+t^2$ and
$H(t)=t^{3/2}+t^{11/5}$. The infima are $b_0=1/3$ and
$a_0=5/16$, respectively, and $1/3+5/16>3/5$.}
\label{fig:mixed-ratios}
\end{figure}
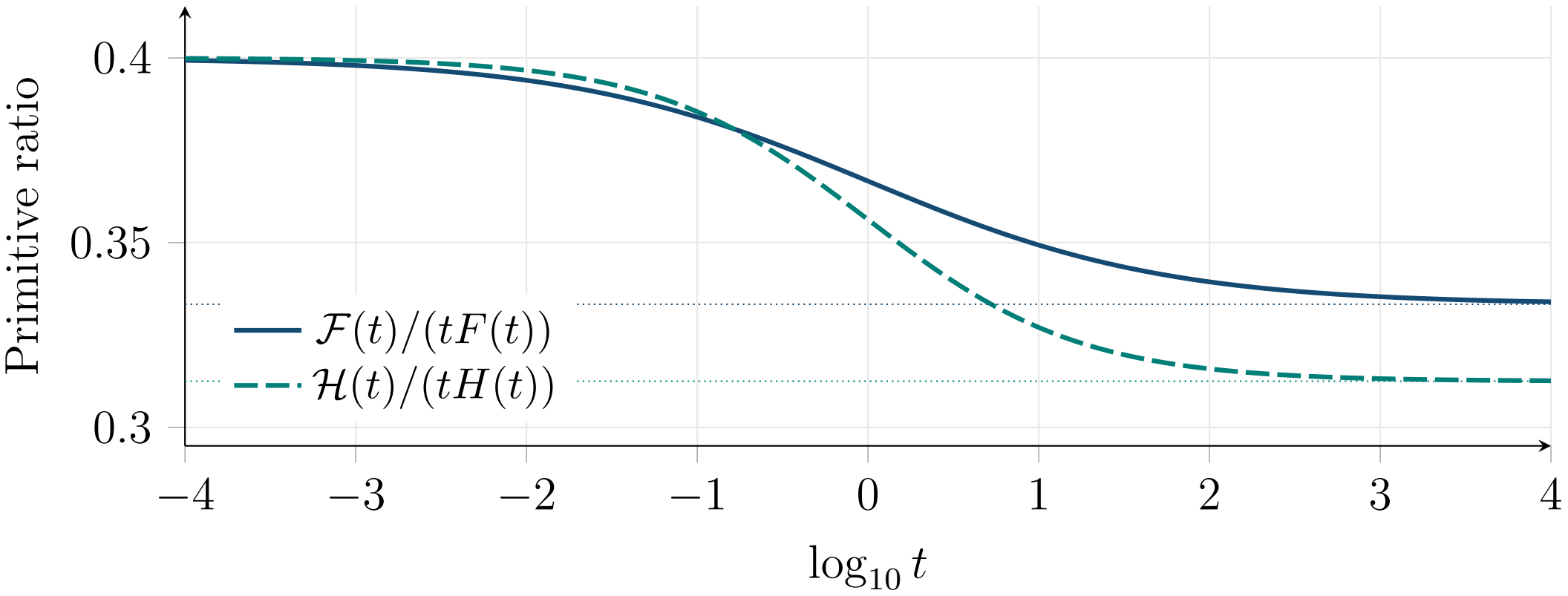

Figure~\ref{fig:rellich-half-plane} shows the strict positivity condition
on the sum of the primitive bounds. Figure~\ref{fig:mixed-ratios}
shows how the primitive ratios approach the bounds dictated by the
larger exponents in Corollary~\ref{cor:mixed-powers}.

\appendix

\section{The differential Rellich identity}\label{app:rellich}

We use the differential form of the bilinear Rellich identity for a general vector field~\cite{M93}. For a systematic treatment of this identity and its applications to elliptic Hamiltonian systems, see \cite[Part~I]{MLNM}. For $X\in C^1(\R^n;\R^n)$ and $u,v\in C^2(\R^n)$, the identity reads as follows, where $(\nabla X)^{\rm sym}=\frac12(\nabla X+\nabla X^{\rm T})$:
\begin{multline*}
 \dv\Bigl[(X\cdot\nabla u)\nabla v+(X\cdot\nabla v)\nabla u-(\nabla u\cdot\nabla v)X\Bigr]\\
 =2\,\nabla u\cdot(\nabla X)^{\rm sym}\nabla v-(\dv X)\nabla u\cdot\nabla v+(X\cdot\nabla u)\Delta v+(X\cdot\nabla v)\Delta u .
\end{multline*}
To verify the divergence formula, the product rule gives
\[
 \dv\big((X\cdot\nabla u)\nabla v\big)
 =\nabla u\cdot(\nabla X)\nabla v
   +(D^2u\,X)\cdot\nabla v+(X\cdot\nabla u)\Delta v,
\]
where $D^2u$ is the Hessian matrix. Interchanging $u$ and $v$ gives the second divergence. The two Hessian terms sum to $X\cdot\nabla(\nabla u\cdot\nabla v)$, which cancels the corresponding term in $\dv((\nabla u\cdot\nabla v)X)$. The two Jacobian terms sum to $2\nabla u\cdot(\nabla X)^{\rm sym}\nabla v$.

Along a solution, $(X\cdot\nabla u)\Delta v=-aX\cdot\nabla u^{q+1}$ and $(X\cdot\nabla v)\Delta u=-bX\cdot\nabla v^{p+1}$. For compactly supported $X$ the integral of the divergence is zero, and integration by parts turns the two source terms into $\int(\dv X)(a u^{q+1}+b v^{p+1})$. For $X=x\eta$, the other volume terms are
\[
 \bigl(2\eta-(n\eta-w)\bigr)\nabla u\cdot\nabla v
     -2w(\omega_x\cdot\nabla u)(\omega_x\cdot\nabla v).
\]
Moving these terms to the opposite side gives
\begin{equation}\label{eq:rellichdiff}
 a(nE_f-W_f)+b(nE_g-W_g)=(n-2)\int\eta\,\nabla u\cdot\nabla v+\int w\bigl(2\,\partial_\omega u\,\partial_\omega v-\nabla u\cdot\nabla v\bigr),
\end{equation}
where $\partial_\omega=\omega_x\cdot\nabla$.

\section{Other approaches to the cutoff flux}\label{app:alternatives}

\begin{remark}
The general vector-field Rellich identity determines both the coefficient of the interior energy and the radial term to be controlled. For $X=(x-x_0)\eta(x-x_0)$ the symmetric part of $\nabla X$ is $\eta I_n-w\,\omega\otimes\omega$, and its rank-one part is the radial second moment that the comparison on the rays from $x_0$ controls. In the mean over the centres this comparison bounds the cutoff flux by $(n-2)\overline T$, up to the localisation and truncation errors, and the term $(n-2)\overline T$ cancels exactly in \eqref{eq:exact}. The remaining coefficient $c_1+c_2=\gamma$ is positive precisely below the critical hyperbola, whereas the flux estimate in Proposition~\ref{prop:pressure} holds for every pair $(p,q)$ with $pq>1$. This is why the method is not affected by the ground states on the critical hyperbola, which defeat every attempt based on a positive pointwise form. Proposition~\ref{prop:pressure} uses the equation in an essential and nonlocal way: the representation $u=K*g$ as an equality and the exact endpoint values \eqref{eq:endpoint}. No analogue can hold for supersolutions: combined with the rest of the argument it would exclude positive supersolutions throughout the subcritical range, whereas the inequalities $-\Delta u\ge v^p$, $-\Delta v\ge u^q$ have positive solutions when $\max\{\alpha,\beta\}<n-2$. The only kernel properties used are positivity, homogeneity, radial monotonicity, the formula for $\partial_s\mathcal K$ and the tail bounds, so the scheme should extend to systems governed by Riesz kernels, such as the fractional and the polyharmonic Lane--Emden systems, with $n-2$ replaced by $n-2\varsigma$ for the operator $(-\Delta)^{\varsigma}$, $0<\varsigma<n/2$.
\end{remark}

\begin{remark}[Truncations and the role of the comparison on rays]\label{rem:truncRellich}
It is natural to ask whether the truncations could be used directly in the Rellich identity, level by level, as in the method of De Giorgi and Stampacchia, instead of through the comparison on rays. The answer explains why Lemma~\ref{lem:interval} is needed. Since $u,v>0$, the right sides $v^p$ and $u^q$ are smooth, and so are $u$ and $v$, by a bootstrap argument. Let $k,h>0$ be regular values of $u$ and of $v$, and let $(k,h)$ be a regular value of the map $(u,v):\R^n\to\R^2$ on $\{u=k\}\cap\{v=h\}$, so that the two level surfaces meet transversally and $D_{k,h}$ has a Lipschitz boundary; by Sard's theorem, applied to $u$, to $v$ and to $(u,v)$, this holds for almost every pair $(k,h)$. Put
\[
 D_{k,h}=\{u>k\}\cap\{v>h\},\qquad F=(X\cdot\nabla u)\nabla v+(X\cdot\nabla v)\nabla u-(\nabla u\cdot\nabla v)X ,
\]
with $X=x\eta$ as in Section~\ref{sec:rellich}, and $\mathbf n$ the outer unit normal to $D_{k,h}$. On $\{u=k\}$ the outer normal to $D_{k,h}$ is $-\nabla u/|\nabla u|$, and there $F\cdot\mathbf n=-(X\cdot\nabla v)|\nabla u|$; on $\{v=h\}$ one finds $F\cdot\mathbf n=-(X\cdot\nabla u)|\nabla v|$. Integrating the differential identity of Appendix~\ref{app:rellich} over $D_{k,h}$ and using the equations we obtain
\begin{multline}\label{eq:truncRellich}
 \int_{D_{k,h}}\bigl[2\,\nabla u\cdot(\nabla X)^{\rm sym}\nabla v-(\dv X)\nabla u\cdot\nabla v\bigr]-a\int_{D_{k,h}}X\cdot\nabla u^{q+1}-b\int_{D_{k,h}}X\cdot\nabla v^{p+1}\\
 =-\int_{\{u=k\}\cap\{v>h\}}(X\cdot\nabla v)\,|\nabla u|\,d\mathcal H^{n-1}-\int_{\{v=h\}\cap\{u>k\}}(X\cdot\nabla u)\,|\nabla v|\,d\mathcal H^{n-1}.
\end{multline}
This identity is exact. Two observations show what it can and cannot give.

First, the Rellich form is bilinear in the pair of functions, and $\nabla(u-k)_+=\mathbf 1_{\{u>k\}}\nabla u$. If \eqref{eq:truncRellich} is integrated against measures $d\nu_q(k)\,d\nu_p(h)$ on the levels, the coarea formula turns the boundary terms into volume integrals, and the result is the Rellich identity for the pair $(\Phi(u),\Psi(v))$, where $\Phi(s)=\int_0^\infty(s-k)_+\,d\nu_q(k)$ and $\Psi(s)=\int_0^\infty(s-h)_+\,d\nu_p(h)$. With $d\nu_q(k)=qk^{q-1}dk$ and $d\nu_p(h)=ph^{p-1}dh$ this is the identity for $(u^{q+1}/(q+1),\,v^{p+1}/(p+1))$. It is again a local identity, and, as discussed in the introduction, we do not know of a local positive form of this kind that reaches the critical hyperbola. In Section~\ref{sec:pressure} the same integration over the levels is applied to the representation $u=K*g$, $v=K*f$, which is not local, and this is the difference.

Second, on a single pair of levels the boundary terms in \eqref{eq:truncRellich} have a sign only if $x\cdot\nabla v\le0$ on $\{u=k\}$ and $x\cdot\nabla u\le0$ on $\{v=h\}$, that is, if the solution is radially nonincreasing in the support of $\eta$. This is the case for radial solutions, for which the conjecture has long been known \cite{M90,M93,SZ}. For general solutions in $\R^n$ such monotonicity is not available, since there is no boundary from which to start a moving plane argument. The comparison of Lemma~\ref{lem:interval}, with the endpoint values $u(x_\pm)=\tau$ of \eqref{eq:endpoint} and the monotonicity of $t\mapsto|I\cap(J+t)|$ in $|t-t_0|$, supplies on each ray from a centre, and in the mean over the centres, the information that radial monotonicity supplies in the radial case of \cite{M90}.
\end{remark}

\begin{remark}[An $n$-dimensional form of Lemma~\ref{lem:interval}]\label{rem:question}
The comparison on rays enters the proof through three properties of the ray components: their endpoint values are exactly the levels, their overlap function $t\mapsto|I\cap(J+t)|$ in the variable $\log|x-x_0|$ is a nonincreasing function of $|t-t_0|$, and along two rays from the same centre the normalised kernel \eqref{eq:EF} depends only on $s-s'$. The first property survives in $\R^n$, the other two do not. We state the natural $n$-dimensional candidate for Lemma~\ref{lem:interval}, show that it is false, and identify the form that is true.

For a bounded open set $\Omega\subset\R^n$ let $G_\Omega(x,y)$ be the Green function of $-\Delta$ in $\Omega$ with zero boundary values, extended by zero when $x\notin\Omega$ or $y\notin\Omega$. If $\Omega$ is a bounded connected component of $\{u>\tau\}$, then $u=\tau$ on $\partial\Omega$ and $-\Delta(u-\tau)=g$ in $\Omega$, so that
\[
 (u(x)-\tau)_+=\int G_\Omega(x,y)\,g(y)\,dy\qquad(x\in\Omega),
\]
and $K(x-y)-G_\Omega(x,y)$ is the harmonic extension to $\Omega$ of the boundary values of $K(\cdot-y)$. This is the $n$-dimensional counterpart of $\mathcal K-\overline{\mathcal K}_I$, and the boundary value $u=\tau$ plays the role of \eqref{eq:endpoint}.

\smallskip
\noindent\textbf{Question.} Let $\Omega,\Omega'\subset\R^n$ be bounded open sets and $e\in\Sph$. Is it true that
\begin{equation}\label{eq:question}
 \int_{\Omega\times\Omega'}\bigl(G_\Omega(x,y)+G_{\Omega'}(y,x)\bigr)\,dx\,dy\le(n-2)\int_{\Omega\times\Omega'}D_e(x,y)\,K(x-y)\,dx\,dy\ ?
\end{equation}
where $D_e(x,y)=(e\cdot(x-y))^2/|x-y|^2$ is the squared cosine of the angle between $x-y$ and $e$.

\smallskip
Since $0\le G_\Omega(x,y)\le K(x-y)$, an affirmative answer gives at once the analogue of \eqref{eq:interval} with weights: for $c,c'\ge0$, the left side with $c\,G_\Omega+c'\,G_{\Omega'}$ is bounded by the integral of $\bigl((n-2)\min\{c,c'\}D_e+|c-c'|\bigr)K$. Summing over the components $\Omega$ of $\{u>\tau\}$ and $\Omega'$ of $\{v>\sigma\}$ and integrating in $d\nu_q(\tau)\,d\nu_p(\sigma)$, as in Section~\ref{sec:pressure}, the left side becomes the interaction integrated against the truncations $(u-\tau)_+$ and $(v-\sigma)_+$, and \eqref{eq:layer} produces the coefficients $a$ and $b$ exactly as on the rays.

Inequality \eqref{eq:question} holds with equality when $\Omega=\Omega'$ is a ball. For the unit ball $B$ one has $\int_BG_B(x,y)\,dy=(1-|x|^2)/(2n)$ and $\int_BK(x-y)\,dy=\frac1{2(n-2)}-\frac{|x|^2}{2n}$, so that the left side equals $\frac{2|B|}{n(n+2)}$ and $\int_{B\times B}K=\frac{2|B|}{(n-2)(n+2)}$; by rotation invariance $\int_{B\times B}D_eK$ does not depend on $e$, hence equals its mean over $\Sph$, which is $\frac1n\int_{B\times B}K$, and the right side equals $\frac{2|B|}{n(n+2)}$ as well. This agrees with the fact that for radial solutions the comparison is exact.

The answer is negative, already for $\Omega=\Omega'$ an ellipsoid. Let $E=A(B)$, where $B$ is the unit ball and $A=\mathrm{diag}(a_1,\dots,a_n)$ with $a_i>0$. The torsion function of $E$ is $\psi_E(x)=\bigl(1-\sum_ix_i^2/a_i^2\bigr)/\bigl(2\sum_ia_i^{-2}\bigr)$, and since $\int_EG_E(x,y)\,dy=\psi_E(x)$ the left side of \eqref{eq:question} equals
\[
 2\int_E\psi_E=\frac{2|E|}{(n+2)\sum_ia_i^{-2}} .
\]
For the right side we take $n=3$. For every integrable $F$ we have $\int_{E\times E}F(x-y)\,dx\,dy=\int\rho_E(z)F(z)\,dz$, where $\rho_E(z)=|E\cap(E+z)|=\det A\,\rho_B(A^{-1}z)$ and, for the unit ball of $\R^3$, $\rho_B(w)=\pi(4+|w|)(2-|w|)^2/12$ for $|w|\le2$. The function $F=D_eK=(e\cdot z)^2/(4\pi|z|^3)$ is homogeneous of degree $-1$, and $\int_0^2\rho_B(r)\,r\,dr=8\pi/15$; the change of variables $z=Aw$ in polar coordinates gives
\[
 \int_{E\times E}D_e(x,y)K(x-y)\,dx\,dy=\frac2{15}(\det A)^2\int_{\mathbb S^2}\frac{(e\cdot A\theta)^2}{|A\theta|^3}\,d\mathcal H^2(\theta).
\]
Hence, for $n=3$, the ratio of the right side to the left side of \eqref{eq:question} is
\[
 \mathcal Q(A,e)=\frac{\det A\,\sum_ia_i^{-2}}{4\pi}\int_{\mathbb S^2}\frac{(e\cdot A\theta)^2}{|A\theta|^3}\,d\mathcal H^2(\theta),
\]
which equals $1$ for the ball, in agreement with the computation above. For the oblate spheroid $a_1=a_2=1$, $a_3=c<1$, and $e=e_3$, the normal to the equatorial plane,
\[
 \mathcal Q=\frac{c\,(2+c^{-2})}{2}\int_{-1}^1\frac{c^2t^2}{\bigl(1-(1-c^2)t^2\bigr)^{3/2}}\,dt ,
\]
and the integral is elementary. With $\varkappa=\sqrt{1-c^2}$,
\[
 \int_{-1}^1\frac{t^2}{(1-\varkappa^2t^2)^{3/2}}\,dt=\frac2{\varkappa^2c}-\frac{2\arcsin\varkappa}{\varkappa^3},
 \qquad
 \mathcal Q=(2c^2+1)\Bigl(\frac1{\varkappa^2}-\frac{c\,\arcsin\varkappa}{\varkappa^3}\Bigr).
\]
For $c=1/2$ we have $\varkappa=\sqrt3/2$, $\arcsin\varkappa=\pi/3$, and
\[
 \mathcal Q=2-\frac{2\pi}{3\sqrt3}<1 ,
\]
because $2\pi>3\sqrt3$. Thus \eqref{eq:question} fails for a flattened set and a direction normal to it.

What is true is the one-dimensional inequality of Lemma~\ref{lem:interval} along the rays from a centre $x_0$. On a ray component the extension used there is the affine interpolation, in the variable $s=\log|x-x_0|$, of the endpoint values, so that the operator $-\Delta$ of \eqref{eq:question} is replaced by $-\partial_s^2$, the second derivative along the ray in the Emden--Fowler variable, which is the operator of the radial problem \cite{M90}. The ellipsoid shows that this replacement cannot be avoided. Since the rays issue from the centre of the cutoff, the comparison is made with respect to the radial derivative which appears in the cutoff flux of the Rellich identity. On a set flattened orthogonally to the radial direction the Laplacian also feels the transverse directions and the sign is lost, while $-\partial_s^2$ does not; this is why the argument is carried out along rays.
\end{remark}

\section{The integrable case without truncations}\label{sec:integrable}

If $u^{q+1}$, $v^{p+1}$ and $|\nabla u|\,|\nabla v|$ are integrable over $\R^n$, then replacing $\eta$ by $\eta(\cdot/R)$ in \eqref{eq:rellichdiff} and letting $R\to\infty$ (the terms with $w$ are bounded by $C\int_{R<|x|<2R}(u^{q+1}+v^{p+1}+|\nabla u||\nabla v|)$ and tend to zero) gives the Pohozaev identity $n(a\int u^{q+1}+b\int v^{p+1})=(n-2)\int\nabla u\cdot\nabla v$. If, in addition, the boundary terms produced by integrating $v\Delta u$ and $u\Delta v$ by parts on $B_R$ vanish in the mean as $R\to\infty$, then $\int\nabla u\cdot\nabla v=\int u^{q+1}=\int v^{p+1}$ and the identity becomes $\gamma\int u^{q+1}=0$, which is impossible in the subcritical range; Proposition~\ref{prop:integrable} makes this precise. We show that the condition on the gradients can be weakened to a condition on dyadic annuli, and that for $\gamma\ge0$ this condition follows from a decay condition on the tails of $u^{q+1}$ and $v^{p+1}$. The argument averages the Rellich identity over the radius. It uses neither truncations nor the comparison on rays nor the representation $u=K*g$, $v=K*f$, and for this reason it also shows where Proposition~\ref{prop:pressure} is needed.

Let $(u,v)$ be a positive solution of \eqref{eq:LE}; by Lemma~\ref{lem:pq}, $pq>1$. For $\rho>0$ we use the annuli
\[
 A_\rho=\{x\in\R^n:\rho<|x|<2\rho\},\qquad A'_\rho=\{x\in\R^n:\rho/2<|x|<4\rho\},
\]
and the functions
\[
 G=a\,u^{q+1}+b\,v^{p+1},\qquad
 \mathcal M(\rho)=\int_{A_\rho}\Bigl(|\nabla u|\,|\nabla v|+\frac{u\,|\nabla v|+v\,|\nabla u|}{|x|}\Bigr)dx,
\]
where $a=1/(q+1)$ and $b=1/(p+1)$ as in Section~\ref{sec:intro}. The quantity $\mathcal M(\rho)$ collects the mixed terms that appear on the spheres $\partial B_R$, $\rho<R<2\rho$. When $u^{q+1}$ and $v^{p+1}$ are integrable over $\R^n$ we put
\[
 I_u=\int u^{q+1},\qquad I_v=\int v^{p+1},\qquad \mathcal S_u(\rho)=\int_{A'_\rho}u^{q+1},\qquad \mathcal S_v(\rho)=\int_{A'_\rho}v^{p+1};
\]
the tails $\mathcal S_u(\rho)$ and $\mathcal S_v(\rho)$ tend to zero as $\rho\to\infty$.

\subsection*{The averaged identity}
Take $X=x$ in the differential identity of Appendix~\ref{app:rellich}, so that $(\nabla X)^{\rm sym}=I_n$ and $\dv X=n$, and integrate over $B_R$. Since $a\,x\cdot\nabla u^{q+1}+b\,x\cdot\nabla v^{p+1}=\dv(xG)-nG$, we obtain, for every $R>0$,
\begin{equation}\label{eq:ballrellich}
 n\int_{B_R}G-(n-2)\int_{B_R}\nabla u\cdot\nabla v=R\int_{\partial B_R}G\,d\mathcal H^{n-1}+R\int_{\partial B_R}\bigl(2\,\partial_\nu u\,\partial_\nu v-\nabla u\cdot\nabla v\bigr)\,d\mathcal H^{n-1},
\end{equation}
where $\nu=x/|x|$ is the exterior normal. Multiplying the first equation in \eqref{eq:LE} by $v$, and the second by $u$, and integrating by parts,
\begin{equation}\label{eq:balltest}
 \int_{B_R}\nabla u\cdot\nabla v=\int_{B_R}v^{p+1}+\int_{\partial B_R}v\,\partial_\nu u\,d\mathcal H^{n-1}=\int_{B_R}u^{q+1}+\int_{\partial B_R}u\,\partial_\nu v\,d\mathcal H^{n-1}.
\end{equation}
Identity \eqref{eq:ballrellich} is \eqref{eq:rellichdiff} with the cutoff $\eta$ replaced by the characteristic function of $B_R$: the first term on the right is the sharp form of the cutoff flux $aW_f+bW_g$, and the second is the sharp form of the last term in \eqref{eq:rellichdiff}.

We average \eqref{eq:ballrellich} and \eqref{eq:balltest} over
$R\in(\rho,2\rho)$, rather than selecting a special radius. This
average is also obtained by testing the differential identity with
a radial Lipschitz cutoff that decreases linearly from $1$ to $0$
across this annulus. For a function $\Psi$ of $R$, define
\[
 \langle\Psi\rangle_\rho
 =\frac1\rho\int_\rho^{2\rho}\Psi(R)\,dR.
\]
The coarea formula and $R\le2\rho$ give
\[
 \frac1\rho\int_\rho^{2\rho}
 R\int_{\partial B_R}G\,d\mathcal H^{n-1}\,dR
 =\frac1\rho\int_{A_\rho}|x|G(x)\,dx
 \le2\int_{A_\rho}G(x)\,dx.
\]
Also
$|2\partial_\nu u\,\partial_\nu v-\nabla u\cdot\nabla v|
\le3|\nabla u||\nabla v|$. The two boundary terms in
\eqref{eq:balltest} are bounded by
$v|\nabla u|+u|\nabla v|$. Averaging these estimates and using
$|x|\in(\rho,2\rho)$ yields the inequalities below, where
$\mathcal M(\rho)$ is defined above:
\begin{equation}\label{eq:averaged}
\begin{gathered}
 \Bigl|\Bigl\langle n\int_{B_R}G-(n-2)\int_{B_R}\nabla u\cdot\nabla v\Bigr\rangle_\rho\Bigr|\le2\int_{A_\rho}G+6\,\mathcal M(\rho),\\
 \Bigl|\Bigl\langle\int_{B_R}\nabla u\cdot\nabla v\Bigr\rangle_\rho-\Bigl\langle\int_{B_R}v^{p+1}\Bigr\rangle_\rho\Bigr|+\Bigl|\Bigl\langle\int_{B_R}\nabla u\cdot\nabla v\Bigr\rangle_\rho-\Bigl\langle\int_{B_R}u^{q+1}\Bigr\rangle_\rho\Bigr|\le4\,\mathcal M(\rho).
\end{gathered}
\end{equation}

\begin{proposition}\label{prop:integrable}
Let $(u,v)$ be a positive solution with $u^{q+1},v^{p+1}\in L^1(\R^n)$ and $\mathcal M(\rho)\to0$ as $\rho\to\infty$. Then $I_u=I_v$ and $\gamma\,I_u=0$; in particular $\gamma=0$.
\end{proposition}

\begin{proof}
The functions $R\mapsto\int_{B_R}u^{q+1}$ and $R\mapsto\int_{B_R}v^{p+1}$ are nondecreasing with limits $I_u$ and $I_v$, so their averages over $(\rho,2\rho)$ converge to $I_u$ and $I_v$. By the second inequality in \eqref{eq:averaged}, $\langle\int_{B_R}\nabla u\cdot\nabla v\rangle_\rho$ converges to $I_v$ and to $I_u$, so $I_u=I_v$. Since $G\in L^1(\R^n)$, the right side of the first inequality in \eqref{eq:averaged} tends to zero, while the left side tends to $|naI_u+nbI_v-(n-2)I_u|=|\gamma|\,I_u$. Since $u>0$, $I_u>0$.
\end{proof}

\subsection*{The mixed terms on the annuli}
The condition $\mathcal M(\rho)\to0$ concerns the gradients. For $\gamma\ge0$ it can be reduced to the tails of $u^{q+1}$ and $v^{p+1}$ by interior estimates. The scaling we use is not \eqref{eq:dil} but the one that preserves $\int u^{q+1}$ and $\int v^{p+1}$:
\begin{equation}\label{eq:Lscaling}
 \tilde u(y)=\rho^{na}u(\rho y),\qquad\tilde v(y)=\rho^{nb}v(\rho y),\qquad y\in\R^n .
\end{equation}
Since $na+2-nbp=n(a+b)-(n-2)=\gamma$ and in the same way $nb+2-naq=\gamma$, the pair $(\tilde u,\tilde v)$ solves
\begin{equation}\label{eq:Lrescaled}
 -\Delta\tilde u=\rho^{\gamma}\,\tilde v^{p},\qquad-\Delta\tilde v=\rho^{\gamma}\,\tilde u^{q}\qquad\text{in }\R^n ,
\end{equation}
and, because $na(q+1)=nb(p+1)=n$, the change of variables $x=\rho y$ gives $\int_{A'_1}\tilde u^{q+1}=\mathcal S_u(\rho)$ and $\int_{A'_1}\tilde v^{p+1}=\mathcal S_v(\rho)$.

\begin{lemma}\label{lem:mixed}
Assume $\gamma\ge0$ and $u^{q+1},v^{p+1}\in L^1(\R^n)$. There is a universal $C$ such that for every $\rho>0$
\begin{equation}\label{eq:mixed}
 \mathcal M(\rho)\le C\Bigl(\rho^{\gamma}\,\mathcal S_v(\rho)^{1-b}\,\mathcal S_u(\rho)^{1-a}+\mathcal S_u(\rho)+\mathcal S_v(\rho)+\rho^{-\gamma}\,\mathcal S_u(\rho)^{a}\,\mathcal S_v(\rho)^{b}\Bigr).
\end{equation}
\end{lemma}

\begin{proof}
Fix $\rho$, let $(\tilde u,\tilde v)$ be given by \eqref{eq:Lscaling}, and write $\mathcal S_u=\mathcal S_u(\rho)$, $\mathcal S_v=\mathcal S_v(\rho)$. From $\nabla\tilde u(y)=\rho^{na+1}\nabla u(\rho y)$, $\nabla\tilde v(y)=\rho^{nb+1}\nabla v(\rho y)$, $|y|^{-1}=\rho|x|^{-1}$ and $na+nb+2-n=\gamma$ we get
\begin{equation}\label{eq:Mscaling}
 \mathcal M(\rho)\le\rho^{-\gamma}\int_{A_1}\bigl(|\nabla\tilde u|\,|\nabla\tilde v|+\tilde u\,|\nabla\tilde v|+\tilde v\,|\nabla\tilde u|\bigr)dy ,
\end{equation}
where we used $|y|>1$ on $A_1$. Put $r_1=(p+1)/p=1/(1-b)$, $r_2=(q+1)/q=1/(1-a)$ and $U=\{3/4<|y|<3\}$, so that $A_1\subset\subset U\subset\subset A'_1$. Since $pq>1$, we have $r_1<q+1$ and $r_2<p+1$. Indeed, the first is equivalent to
$p+1<p(q+1)$ and the second to $q+1<q(p+1)$, both
equivalent to $pq>1$. H\"older's inequality on $A'_1$ gives $\|\tilde u\|_{L^{r_1}(A'_1)}\le C\mathcal S_u^{a}$ and $\|\tilde v\|_{L^{r_2}(A'_1)}\le C\mathcal S_v^{b}$. Moreover $\|\tilde v^p\|_{L^{r_1}(A'_1)}=\mathcal S_v^{1-b}$ and $\|\tilde u^q\|_{L^{r_2}(A'_1)}=\mathcal S_u^{1-a}$. The interior Calder\'on--Zygmund estimate \cite[Theorem~9.11]{GT} applied to \eqref{eq:Lrescaled} gives
\begin{equation}\label{eq:CZmixed}
 \|\tilde u\|_{W^{2,r_1}(U)}\le C\bigl(\rho^{\gamma}\mathcal S_v^{1-b}+\mathcal S_u^{a}\bigr),\qquad
 \|\tilde v\|_{W^{2,r_2}(U)}\le C\bigl(\rho^{\gamma}\mathcal S_u^{1-a}+\mathcal S_v^{b}\bigr).
\end{equation}

If $r_1<n$ and $r_2<n$, the Sobolev embedding on the Lipschitz domain $U$ bounds $\nabla\tilde u$ in $L^{r_1^*}(U)$ and $\nabla\tilde v$ in $L^{r_2^*}(U)$ by the right sides of \eqref{eq:CZmixed}, where
\[
 \frac1{r_1^*}=1-b-\frac1n,\qquad\frac1{r_2^*}=1-a-\frac1n,\qquad\frac1{r_1^*}+\frac1{r_2^*}=2-a-b-\frac2n=1-\frac\gamma n\le1 .
\]
This is the only point where $\gamma\ge0$ is used. If $r_1\ge n$, the gradient $\nabla\tilde u$ is bounded in every $L^\lambda(U)$ with $\lambda<\infty$, with a constant depending on $\lambda$, and we replace $r_1^*$ by an exponent large enough to keep the sum of the reciprocals at most $1$; the case $r_2\ge n$ is the same. H\"older's inequality on $A_1$ now gives
\[
 \int_{A_1}|\nabla\tilde u|\,|\nabla\tilde v|\le C\bigl(\rho^{\gamma}\mathcal S_v^{1-b}+\mathcal S_u^{a}\bigr)\bigl(\rho^{\gamma}\mathcal S_u^{1-a}+\mathcal S_v^{b}\bigr)
 =C\bigl(\rho^{2\gamma}\mathcal S_v^{1-b}\mathcal S_u^{1-a}+\rho^{\gamma}\mathcal S_v+\rho^{\gamma}\mathcal S_u+\mathcal S_u^{a}\mathcal S_v^{b}\bigr).
\]
The other two terms need no embedding: $r_2$ is the conjugate exponent of $q+1$, so
\[
 \int_{A_1}\tilde u\,|\nabla\tilde v|\le\|\tilde u\|_{L^{q+1}(A_1)}\|\nabla\tilde v\|_{L^{r_2}(U)}\le C\bigl(\rho^{\gamma}\mathcal S_u+\mathcal S_u^{a}\mathcal S_v^{b}\bigr),
\]
and in the same way $\int_{A_1}\tilde v\,|\nabla\tilde u|\le C(\rho^{\gamma}\mathcal S_v+\mathcal S_u^{a}\mathcal S_v^{b})$. Inserting these bounds in \eqref{eq:Mscaling} gives \eqref{eq:mixed}.
\end{proof}

\begin{theorem}\label{thm:integrable}
Assume \eqref{eq:sub}. Then \eqref{eq:LE} has no positive solution such that $u^{q+1},v^{p+1}\in L^1(\R^n)$ and
\begin{equation}\label{eq:taildecay}
 \mathcal S_v(\rho)^{1-b}\,\mathcal S_u(\rho)^{1-a}=o\bigl(\rho^{-\gamma}\bigr)\qquad(\rho\to\infty).
\end{equation}
\end{theorem}

\begin{proof}
Under \eqref{eq:sub}, $\gamma>0$, so the last term in \eqref{eq:mixed} tends to zero and \eqref{eq:taildecay} takes care of the first. Thus $\mathcal M(\rho)\to0$, and Proposition~\ref{prop:integrable} gives $\gamma=0$, a contradiction.
\end{proof}

\begin{remark}
On the critical hyperbola, $\gamma=0$, the scaling \eqref{eq:Lscaling} coincides with \eqref{eq:dil}, and \eqref{eq:mixed} shows that $\mathcal M(\rho)\to0$ as soon as $u^{q+1}$ and $v^{p+1}$ are integrable. Proposition~\ref{prop:integrable} then gives $\int u^{q+1}=\int v^{p+1}$ for every positive solution in this class, and nothing more, as it must be since the ground states exist there.
\end{remark}

\begin{remark}[Why the integrable case does not shorten the proof]
Condition \eqref{eq:taildecay} holds, together with the integrability of $u^{q+1}$ and $v^{p+1}$, whenever $\mathcal S_u(\rho)+\mathcal S_v(\rho)\le C\rho^{n-\alpha-\beta-2}$. Indeed $\alpha+\beta+2=2/(1-a-b)$, so that $n-\alpha-\beta-2=-\gamma/(1-a-b)$, and the left side of \eqref{eq:taildecay} is then at most $C\rho^{-\gamma(2-a-b)/(1-a-b)}=o(\rho^{-\gamma})$. But this scale-invariant bound is exactly what Section~\ref{sec:proof} derives from Proposition~\ref{prop:pressure}, and once it is known the contradiction in Section~\ref{sec:proof} follows directly. The averaged identity therefore cannot replace Proposition~\ref{prop:pressure}, and the reason is visible in \eqref{eq:ballrellich}. The flux $R\int_{\partial B_R}G$ is positive and stands on the right side of an identity whose left side, once \eqref{eq:balltest} is used, is $\gamma$ times a positive quantity up to boundary terms; for a general solution it is of the same order as $\int_{B_R}G$, by scale invariance, and only the angular part of the last term in \eqref{eq:ballrellich} can compensate it. The bound $|2\,\partial_\nu u\,\partial_\nu v-\nabla u\cdot\nabla v|\le3|\nabla u||\nabla v|$ used above discards precisely this compensation. Proposition~\ref{prop:pressure} is the statement that the compensation holds, in the smoothed form \eqref{eq:rellichdiff}, with the exact constant $n-2$; the truncations along rays are the means by which it is proved.
\end{remark}

\section{The weight-transfer errors}\label{app:weightederrors}
\begin{lemma}\label{lem:weightederrors}
Assume the bounds \eqref{eq:local}, the cutoff estimates \eqref{eq:cutoff}, and the selected-component geometry in \eqref{eq:endpoint}. In the level-integrated, physically normalised version of the weighted interval comparison, the additional factor $C\delta(d_I+d_J)$ produces an error bounded by
\[
 C\delta E^{x_0}+C_\delta+C\delta\bigl(L_u(x_0)+L_v(x_0)\bigr).
\]
The constants are independent of the solution and of the centre $x_0$.
\end{lemma}
\begin{proof}
Suppress $x_0$ by translation and write $d=d_{x_0}$, $w=w_{x_0}$, $\eta=\eta_{x_0}$. All quantities below are nonnegative, so Tonelli's theorem allows every interchange of integrals.

\emph{Geometry of selected components.} Let $I$ be a selected component through $x$ at level $\tau$, with endpoints $x_\pm$, and put $d_I=\sup_Id$, $c_I=\inf_Iw>0$. Then $1<|x-x_0|<2$, $|I|\le2\delta\inf_Id\le2\delta d(x)$, hence $|x_\pm-x|\le2\delta d(x)$, $d_I\le(1+2\delta)d(x)\le2d(x)$, $c_I\le w(x)\le Cd(x)^{N-1}$, and $u(x_\pm)=\tau$ by \eqref{eq:endpoint}. In particular
\begin{equation}\label{eq:dIcI}
 d_I\,c_I\le Cd(x)^N\le C\eta(x).
\end{equation}
The same statements hold for a selected component $J$ through $y$ at level $\sigma$, with endpoints $y_\pm$, $v(y_\pm)=\sigma$ and $d_Jc_J\le C\eta(y)$.

\emph{The quantity to be estimated.} Two error factors occur on pairs $(I,J)$ which are both selected: the factor $1+C\delta(d_I+d_J)$ from the transfer of the constant multiplier $a_Ia_J$ to the physical weight $a_n(s)a_n(s')$, and the factor $e^{(n-2)(s_\pm-s)/2}=1+O(\delta d_I)$ (respectively $1+O(\delta d_J)$) from the return of the endpoint terms to physical variables. Both are at most $1+C\delta(d_I+d_J)$ and multiply nonnegative terms. Hence it suffices to bound
\[
 \mathfrak E=\delta\!\!\sum_{\text{selected }(I,J)}\int(d_I+d_J)\Bigl[c_I\overline{\mathcal K}_I+c_J\overline{\mathcal K}_J+\bigl((n-2)\min\{c_I,c_J\}\mathcal D+|c_I-c_J|\bigr)\mathcal K\Bigr]a_na_n',
\]
integrated in $ds\,ds'\,d\omega\,d\omega'\,d\nu_H(\tau)\,d\nu_F(\sigma)$. On a selected component $|s_\pm-s|\le\log(r_+/r_-)\le|I|\le2\delta$, since $r_-\ge1$ and $d\le1$; hence $e^{(n-2)(s_\pm-s)/2}\le e^{(n-2)\delta}\le e^n$. Therefore the endpoint term attached to $I$, after summation over $J$, integration in $\sigma$ and in $\omega'$, is in physical variables at most
\begin{equation}\label{eq:endpointphys}
 e^n\delta\int dx\int_0^{u(x)}c_I\int dy\int_0^{v(y)}\mathbf1_{\{J\text{ selected}\}}(d_I+d_J)\,\frac{K(x_--y)+K(x_+-y)}2\,d\nu_F(\sigma)\,d\nu_H(\tau).
\end{equation}

\emph{Endpoint term attached to $I$, part with $d_I$.} By \eqref{eq:dIcI}, drop the indicator, and integrate first in $\sigma\in(0,v(y))$, which gives $g(y)$, then in $y$, which gives $(K*g)(x_\pm)=u(x_\pm)=\tau$. The contribution is at most
$C\delta\int\eta(x)\int_0^{u(x)}\tau\,d\nu_H(\tau)\,dx\le C\delta\int\eta\,uf=C\delta E_f$, since $\tau<u(x)$ and $\nu_H((0,u(x)))=f(x)$.

\emph{Endpoint term attached to $I$, part with $d_J$.} Split the $y$-integration into $|x-y|\le8\delta d(x)$ and its complement. On the first set, since $d$ is $1$-Lipschitz, $d(y)\le(1+8\delta)d(x)$, and for a selected $J$ through $y$, $d_J\le d(y)+|J|\le d(y)+2\delta d_J$, so $d_J\le(1-2\delta)^{-1}d(y)\le2(1+8\delta)d(x)\le6d(x)$, because $\delta<1/4$. Then $d_Jc_I\le6d(x)w(x)\le C\eta(x)$, and the previous argument gives $C\delta E_f$. On the complement, $|x_\pm-y|\ge|x-y|-|x-x_\pm|\ge6\delta d(x)$ and $d_J\le1$. The points $x_\pm$ lie in $B_{2+\kappa}$ and $6\delta d(x)\le1$, so the tail bound established at the beginning of Section~\ref{sec:pressure} gives
\[
 \int_{\{|x_\pm-y|\ge6\delta d(x)\}}K(x_\pm-y)g(y)\,dy\le C(\delta d(x))^{2-n}.
\]
Integrating in $\tau$, with $\int_0^{u(x)}c_I\,d\nu_H\le w(x)f(x)$, bounds this part by
\[
 C\delta^{3-n}\int_{B_{2+\kappa}}f(x)w(x)d(x)^{2-n}\,dx\le C_\delta\int_{B_4}f\le C_\delta,
\]
because $w\,d^{2-n}\le Cd^{N+1-n}\le C$.

\emph{Endpoint term attached to $J$.} Exchange the roles of $(u,\tau,x,I,f,\nu_H)$ and $(v,\sigma,y,J,g,\nu_F)$. The part with $d_J$ uses $d_Jc_J\le C\eta(y)$ and $(K*f)(y_\pm)=v(y_\pm)=\sigma$, and gives $C\delta E_g$; the part with $d_I$ is split at $|x-y|=8\delta d(y)$ and gives $C\delta E_g+C_\delta$ in the same way.

\emph{Radial term.} On selected pairs $|t|\le\log2$, so $\mathcal D\le2$ by \eqref{eq:Dcomp}. Moreover $d_I\min\{c_I,c_J\}\le d_Ic_I\le C\eta(x)$ and $d_J\min\{c_I,c_J\}\le d_Jc_J\le C\eta(y)$. After integration in the levels and in the directions, the radial part of $\mathfrak E$ is at most $C\delta\int(\eta(x)+\eta(y))\,d\mu=C\delta(E_f+E_g)$, by \eqref{eq:partial}. This error does not affect the coefficient $n-2$ of the main radial contribution.

\emph{Coefficient difference.} Since $d\le1$, we have $d_I+d_J\le2$, and
\[
 \delta(d_I+d_J)|c_I-c_J|\le
 2\delta\bigl(|w(x)-w(y)|+(w(x)-c_I)+(w(y)-c_J)\bigr).
\]
After integration in the levels, the first term gives $2\delta\int|w(x)-w(y)|\,d\mu\le C\delta E+C_\delta$ by \eqref{eq:capdiff}. For the second, integrate first in $\sigma$ and $y$, which gives $(K*g)(x)=u(x)$; the result is $2\delta L_u$. The third gives $2\delta L_v$ in the same way.

Adding the estimates proves the lemma.
\end{proof}

\section*{Declaration of generative AI and AI-assisted technologies in the manuscript preparation process}
During the preparation of this work the author used Claude (Anthropic) for literature and language assistance. The author reviewed and edited the content and takes full responsibility for the mathematical statements and conclusions.

\end{document}